\documentclass[11pt]{amsart}
\usepackage[margin=2.5cm]{geometry}
\usepackage{amsmath,amssymb,amsfonts,amsthm,amsrefs,mathrsfs}
\usepackage{epic}
\usepackage{amsopn,amscd,graphicx}
\usepackage{color,transparent} 
\usepackage[usenames, dvipsnames]{xcolor}
\usepackage
[colorlinks, breaklinks,
bookmarks = false,
linkcolor = NavyBlue,
urlcolor = ForestGreen,
citecolor = ForestGreen,
hyperfootnotes = false
]
{hyperref}
\usepackage{scalerel}
\usepackage{stackengine,wasysym}
\usepackage{palatino, mathpazo}
\usepackage{multirow}
\usepackage[all,cmtip]{xy}
\usepackage{stmaryrd}
\usepackage{tikz-cd}
\usepackage{yhmath}
\usepackage{enumerate}
\usepackage[dvipsnames]{xcolor}
\usepackage{comment}
 1
 1
 1

\newtheorem{theorem}{Theorem}[section]
\newtheorem{corollary}[theorem]{Corollary}

\newtheorem{lemma}[theorem]{Lemma}
\newtheorem{remark}[theorem]{Remark}

\newtheorem{example}[theorem]{Example}
\theoremstyle{definition}
\newtheorem{definition}[theorem]{Definition}

\newtheoremstyle{named}{}{}{\itshape}{}{\bfseries}{.}{.5em}{\thmnote{#3}#1}
\theoremstyle{named}

\numberwithin{equation}{section}
\newcommand{\zi}{z_{i}}
\newcommand{\zj}{z_{j}}
\newcommand{\zk}{z_{k}}
\newcommand{\zl}{z_{l}}

\newcommand{\parital}{\partial}
\newcommand{\bzi}{\overline{z_{i}}}
\newcommand{\bzj}{\overline{z_{j}}}
\newcommand{\bzk}{\overline{z_{k}}}
\newcommand{\bzl}{\overline{z_{l}}}

\newcommand{\pzi}{\partial z_{i}}
\newcommand{\pzj}{\partial z_{j}}
\newcommand{\pzk}{\partial z_{k}}

\newcommand{\pzt}{\partial z_{t}}
\newcommand{\pbzi}{\partial \overline{z_{i}}}
\newcommand{\pbzj}{\partial \overline{z_{j}}}
\newcommand{\pbzk}{\partial \overline{z_{k}}}

\newcommand{\pbzt}{\partial \overline{z_{t}}}
\newcommand{\p}[1]{\partial^{#1}}
\newcommand{\ap}[1]{\partial_{#1}}
\newcommand{\ol}[1]{\overline{#1}}
\newcommand{\lap}[1]{\Delta_{0}^{#1}}
\newcommand{\innerproduct}[2]{\langle \,#1\,,\,#2\,\rangle_{\omega}}
\newcommand{\V}{V_{\Theta}}
\newcommand{\bg}{\Pi^{(k)}}
\newcommand{\toe}[1]{T^{(k)}_{#1}}

\newcommand{\Cn}{C_{n}}
\newcommand{\Rdeter}{R^{\det}_{\Theta}}
\newcommand{\N}{\mathbb{N}}

\newcommand{\pb}{\bar{\partial}}
\newcommand{\R}{\mathbb{R}}
\newcommand{\C}{\mathbb{C}}
\newcommand{\Z}{\mathbb{Z}}

\def\cC{\mathscr{C}}
\DeclareMathOperator\supp{supp\ }

\newcommand{\innertheta}[2]{\langle\,#1\,,\,#2\,\rangle}
\title{On the fourth coefficient of the Berezin--Toeplitz star product}
\author[Chin-Chia Chang]{Chin-Chia Chang}
\address{Department of Mathematics, Pusan National University, 2, Busandaehak-ro 63beon-
gil, Geumjeong-gu, Busan, 46241, Republic of Korea}
\thanks{The author was partially supported by the DFG project  SFB/TRR 191 (Project-ID 281071066-TRR~191) and is supported by the National Research Foundation of Korea (NRF) grant funded by the Korea government (No. 2023R1A2C1007227).}
\email{cchang@pusan.ac.kr}
\begin{document}
\begin{abstract}
    We use local analytic methods to study the asymptotic expansion of the Berezin--Toeplitz star product, extending the computation to the non-polarized case where the Hermitian metric $\Theta$ need not equal the K\"ahler metric $\omega$, yielding additional geometric terms. We give a direct analytic proof of the separation of variables property using H\"ormander's $L^2$ estimate. This property simplifies the computation of the fourth coefficient $C_3$. Applying the Melin--Sj\"ostrand stationary phase formula to local expansions of Bergman kernels and Toeplitz operators, we obtain an explicit formula for $C_3$, and also derive the result for Berezin--Toeplitz quantization twisted by a Hermitian holomorphic line bundle.
\end{abstract}
\maketitle
\tableofcontents
\section{Introduction and main results} \label{chp:BTQ}

The study of the Bergman kernel opens various directions in complex geometry and geometric analysis. One of them is the Toeplitz operators defined by Bergman projections on compact K\"ahler manifolds, which realize geometric quantization in a K\"ahler geometry setting. By using techniques from microlocal analysis and the theory of Fourier integral operators, one can study the asymptotic expansion of the distribution kernels of the Toeplitz operators. The non-commutativity of the Toeplitz operators gives rise to a deformed algebraic structure on the algebra of smooth functions, known as \text{deformation quantization} on the K\"ahler manifold. Through computing the asymptotic expansion of the symbol of Toeplitz operators and its composition, one can obtain the coefficients of the star product. In this article, we compute the fourth coefficient of the Berezin--Toeplitz star product. 

We begin with the definition of star product:
\begin{definition}\label{def:starproduct}
Let $M$ be a smooth manifold with the Poisson structure $\varPi$. For $f,g \in \cC^{\infty}(M)$, a $star\ product \ \ast$ of $f$ and $g$ is of the form $$f\ast g = \sum_{n=0}^{\infty}\lambda^{n}C_{n}(f,g),$$
where $\lambda$ is a formal parameter, $C_{n}$ is a bidifferential operator for all $n$ and satisfies the following conditions:
\\
If $f, g$ and $h \in \cC^{\infty}(M),$
\begin{enumerate}

\item $\Cn(c,f)=\Cn(f,c)=0$ for all $c \in \mathbb{R}$, $n \geq 1$;
\item $\displaystyle\sum_{a+b=n}C_{a}(C_{b}(f,g),h)=\sum_{a+b=n}C_a(f,C_{b}(g,h))$  for all $n\in\mathbb{N}_0$;
\item $C_{1}(f,g)-C_{1}(g,f)=i\varPi(f,g)$; 
\item $C_{0}(f,g)=f\cdot g=C_{0}(g,f).$
\end{enumerate}
\end{definition}
The bidifferential operator $C_n(\cdot,\cdot)$ is called the coefficient of the star product $\ast.$ It involves the geometric data of the given manifold. Therefore, it is natural to understand and compute the coefficients of the star products. We study the Berezin--Toeplitz star product on compact K\"ahler manifolds, defined via Toeplitz operators. 

Berezin--Toeplitz quantization is closely related to the asymptotic expansion of the Bergman kernel, whose coefficients encode geometric information of the underlying K\"ahler manifold and have important applications in complex geometry. Ma and Marinescu developed a systematic approach to the Bergman kernel asymptotic using spectral methods and analytic localization techniques. Their results cover both K\"ahler and symplectic settings, including the study of generalized Bergman kernel, Toeplitz operators and Berezin--Toeplitz quantization, see \cites{MA20081756,mamarinescubook,mamabtqkahler}. The same geometric structures also arise naturally in mathematical physics. In particular, Bergman kernel asymptotics can be interpreted in terms of the projection onto the lowest Landau level and are related to the quantum Hall effect on curved spaces, see \cite{Douglas2010Bergman}. Karabegov and Schlichenmaier identified the Berezin--Toeplitz quantization in \cite{MR1868597}. They also determined its classifying form and characteristic class, which gives a geometric description of the star product.

The computation of higher-order coefficients becomes increasingly involved, it gives higher order invariants. Xu developed combinatorial methods to compute these coefficients \cites{xuhao,Xu2012An}. A different and natural approach is provided by the development of the study of Bergman kernel, using the techniques of Boutet de Monvel and Sj\"ostrand \cite{bdmsjorsurla} to study the asymptotic expansion of Toeplitz operators. Hsiao applied the stationary phase formula from Melin and Sj\"ostrand \cite{melinsjorfiocomplexphase} to the local asymptotics of Bergman kernels and Toeplitz operators and derived the corresponding coefficients of the Berezin--Toeplitz star product. 

Building on Hsiao's approach and the methods developed in \cites{chinyubtstar, mamabtqkahler}, we further develop this framework to obtain an explicit invariant formula for the fourth coefficient $C_3$ of the Berezin--Toeplitz star product. This helps us understand the higher-order geometric invariants appearing in the expansion, the recursive relation between $C_3$ and the lower-order coefficients, and clarifies the different roles played by the general Hermitian metric $\Theta$ and the polarized metric $\omega$ in the higher-order coefficients, see Section 1.1.

\subsection{Set up}\label{sectionsetup}
We introduce the basic notation for stating the main results. We refer to section \ref{chapter:preliminaries} for details. Let $M$ be a compact K\"ahler manifold of complex dimension $n$ with a smooth Hermitian metric $\innertheta{\cdot}{\cdot}$ on $T^{1,0}M$. By the orthogonality of $T^{1,0}M$ and $T^{0,1}M$, we extend $\innertheta{\cdot}{\cdot}$ to $\C TM$ and $\Lambda^{p,q}T^{*}M\otimes\Lambda^{r,s}T^{*}M$ for $p,q,r,s\in\N_0.$ Let $\Rdeter$ be the curvature of the determinant line bundle of $\Lambda^{1,0}T^{*}M$ with respect to $\Theta$, where $\Theta$ is the real two form induced by $\innertheta{\cdot}{\cdot}.$

Let $(L,h^{L})$ be a positive Hermitian holomorphic line bundle over $M$ with the Hermitian metric $h^L$. Let $s$ be a local holomorphic frame of $L$ over an open set
$D\subset M$. Write $|s|_{h^L}^2=e^{-2\phi}$ on $D$. Let $R^L$ be the curvature induced by $h^L$ such that $R^L=2\partial\overline{\partial}\phi.$ Then $\omega=\frac{\sqrt{-1}}{2\pi}R^{L}$ defines a Hermitian metric on $T^{1,0}M$ denoted by $\innerproduct{\cdot}{\cdot}$. Note that we do not assume $\innerproduct{\cdot}{\cdot}$ to be equal to $\innertheta{\cdot}{\cdot}.$ Let $\Delta_\omega$ denote the complex Laplacian with respect to $\omega$. We write $r=\Delta_\omega\log V_\omega$ and
$\hat r=\Delta_\omega\log V_\Theta$,
where $V_\omega:=\det (\omega_{i,j})$ and $V_\Theta:=\det(\Theta_{i,j})$.

Let $\nabla$ be the Chern connection on $T^{1,0}M$ associated with $\omega$, and $D^{1,0}$ and $D^{0,1}$ denote the type components of the induced connections on tensor bundles. Let $R^{TM}_\omega$ be the Chern curvature with respect to $\nabla$, and $Ric_\omega$ be the Ricci curvature of $\nabla.$ 
By the isomorphism of $\Lambda^{0,1}T^{*}M$ and $T^{1,0}M$ induced by $\omega$, we identify $\operatorname{End}(T^{1,0}M)$ with $\Lambda^{0,1}T^{*}M\otimes \Lambda^{1,0}T^{*}M$. For a $(1,1)$-form $Q$, we write $Q^2=Q\circ Q$ for the form corresponding to the square of the associated endomorphism.
Let $R\in\cC^\infty(M,\Lambda^{1,1}T^{*}M\otimes \Lambda^{1,1}T^{*}M)$ be the tensor corresponding to $R^{TM}_\omega$ under this identification. For $v_1, v_2\in\Lambda^{0,1}T^*M$ and $u_1,u_2\in\Lambda^{1,0}T^*M$, we denote $(v_1\otimes v_2)\widetilde{\otimes}(u_1\otimes u_2):=v_1\otimes u_1\otimes v_2\otimes u_2.$

\subsection{Terminology}\label{subsection:terminology}
In this section, we introduce the star product that appears naturally by considering the Toeplitz operators and Bergman projections.

Let $dv_M=\frac{\Theta^n}{n!}$ be the volume form on $M$ induced by $\innertheta{\cdot}{\cdot}$. Similarly, we denote by $dv_\omega=\frac{\omega^n}{n!}$ the volume form induced by $\langle\cdot,\cdot\rangle_\omega$. Let $L^k=L^{\otimes k}$ be equipped with the induced Hermitian
metric $(h^L)^k$. We have natural inner products on $\cC^\infty_0(M,L^k)$ and $\cC^\infty_0(M)$ denoted by $(\,\cdot\,|\,\cdot\,)_k$ and $(\,\cdot\,|\,\cdot\,)$, respectively.

Let $L^{2}(M,L^{k})$ be the completion of $\cC^\infty _{0}(M,L^{k})$ with respect to $(\,\cdot\,|\,\cdot\,)_{k}$.
The Cauchy-Riemann operator with values in $L^{k}$ is denoted by
\begin{equation*}
\bar\partial:
\begin{aligned}
\cC^{\infty}(M,L^{k}) &\to\cC^\infty\bigl(M, L^{k}\otimes\Lambda^{0,1}T^{*}M\bigr).
\end{aligned}
\end{equation*}
Let $H^{0}(M,L^{k}):=\{f\in\cC^\infty(M,L^{k}):\overline{\parital}f=0\}$. 
\begin{definition}
The \textit{Bergman projection of level k} is an orthogonal projection with respect to $(\cdot|\cdot)_{k}$ from $L^{2}(M,L^{k})$ onto $H^{0}(M,L^{k})$ denoted by $\Pi^{(k)}.$
\end{definition}
\begin{definition}
Let $f$ be a smooth function on $M$, the \textit{Toeplitz operator of level k with symbol $f$} is given by
\begin{equation}\label{eqn:defoftoeplitz}
    T^{(k)}_{f}= \bg\circ M_{f}\circ\bg:L^{2}(M,L^{k})\longrightarrow L^{2}(M,L^{k}),
\end{equation}
where $M_{f}$ is a multiplicative operator defined by $M_{f}(g)(x)=(fg)(x)$ for any $g\in L^{2}(M,L^{k}), x\in M.$ Since $T^{k}_{\bullet}$ maps a function to an operator, we also call $T^{(k)}_{f}$ the \textit{Berezin--Toeplitz quantization with symbol $f$}.
\end{definition}
We recall the $L^2$ operator norm formulation of Berezin--Toeplitz quantization. See \cites{BordemannMeinrenkenSchlichenmaier,schlichenmaire} for the classical setting and \cite{mamabtqkahler}*{Theorem~0.3 and~Remark~0.5} for the setting used here.
\begin{theorem}\label{m.sch}
Let $M$ be a compact K\"ahler manifold and $L$ be a holomorphic positive line bundle over $M.$ With the same notation above, there exists a star product $\ast_{BT}$ on $M$ with $f\ast_{BT} g=\sum_{i=0}^{\infty}k^{-i}C_{i}(f,g)$
such that for any $f,g\in \cC^\infty(M)$ and $N\in\mathbb N_0$, there exists a constant $c_{N,f,g}>0$, independent of $k$, such that
\begin{equation}\label{eqn:btstarproductestimation}
    \left\|\toe{f}\circ\toe{g}-\sum_{j=0}^{N}k^{-j}\toe{C_{j}(f,g)}\right\|\leq c_{N,f,g}k^{-N-1},
\end{equation}
where $\lVert\cdot\lVert$ is the operator norm on the space of bounded operators on $L^2(M,L^{k})$ induced by $(\,\cdot\,|\,\cdot\,)_k$ which is defined using the metric $h^{L^k}$ and the volume form $dv_\Theta.$
\end{theorem}

We call $\ast_{BT}$ the Berezin--Toeplitz star product. For simplicity, one could write 
$$\toe{f}\circ\toe{g}\sim \toe{f\ast_{BT}g}$$ in the sense that $k$ goes to infinity. In the form of Definition \ref{def:starproduct},  we write
\begin{equation}
f\ast_{BT}g=\sum_{j=0}^{\infty}k^{-j}C_j(f,g),
\end{equation}
where the $C_j$ satisfy the four conditions in
Definition~\ref{def:starproduct}, with the Poisson bracket
$\varPi(f,g)=dg(X_f)$ defined by
$2\pi\iota_{X_f}\omega=df$,
see \cite{Ma2008ToeplitzOO}*{(4.77)}.

\begin{remark}
    \rm{Hsiao \cite{chinyubtstar}*{Theorem~1.3} states a $C^0$ operator norm version of the expansion for the same Toeplitz operators. We use the $L^2$ formulation above and Hsiao's local kernel expansions to compute the coefficients $C_j$. These coefficients are uniquely determined by the recurrence obtained from the diagonal kernel expansions, see Section 3.}
\end{remark}

\subsection{Main results}
We begin this section by recalling the known results from Hsiao regarding the first three coefficients:
\begin{theorem}\label{thm:hsiaoc1c2c3}\cite{chinyubtstar}*{Theorem 1.5} In the setting of Section \ref{sectionsetup} and \ref{subsection:terminology}, the first three coefficients of the
Berezin--Toeplitz star product are given by
    \begin{align}
        C_0(f,g)&=fg,\\
        C_1(f,g)&=\frac{-1}{2\pi}\innerproduct{\partial f}{\partial\overline{g}},\label{eq:c1}\\
        C_2(f,g)&=\frac{1}{8\pi^2}\innerproduct{D^{1,0}\partial f}{D^{1,0}\partial\overline
        g}+\frac{1}{4\pi^2}\innerproduct{\bar\partial g\wedge\partial f}{\Rdeter}.\label{eq:c2}
    \end{align}
\end{theorem}

We now formulate our main results in this article:
\begin{theorem}[Main result]\label{thm:main}
Let $(M,\omega)$ be a compact K\"ahler manifold and let
$(L,h^L)$ be a positive Hermitian holomorphic line bundle
with $\omega=\frac{\sqrt{-1}}{2\pi}R^L$.
Let $\Theta$ be the real two form induced by an arbitrary smooth Hermitian metric on $T^{1,0}M$. Define the Toeplitz operators using the metric $(h^L)^k$
on $L^k$ and the volume form
$dv_\Theta=\Theta^n/n!$. For $f,g\in \cC^\infty(M)$, the fourth coefficient of the
Berezin--Toeplitz star product is given by
\begin{equation}\label{eqn:main}
\begin{split}
C_{3}(f,g)=&-\frac{1}{48\pi^{3}}\langle (D^{1,0})^{2}\partial f,(D^{1,0})^{2}\partial\bar{g}\rangle_{\omega}
+\frac{1}{32\pi^{3}}\langle R,D^{0,1}\bar{\partial}\bar{f}\widetilde{\otimes}D^{1,0}\partial \bar{g}\rangle_{\omega}\\&
-\frac{1}{8\pi^{3}}\Big\{\Big(\sum_{k=1}^n\langle D^{0,1}\bar{\partial}g(\overline{e_{k}})\otimes D^{1,0}\partial f(e_{k}),R^{\det}_{\Theta}\rangle_{\omega}\Big)
+\langle (\Rdeter)^2,\bar{\partial}\bar{f}\wedge\partial \bar{g}\rangle_{\omega}\Big\}\\&
-\frac{1}{16\pi^{3}}\Big(\langle D^{0,1}\bar{\partial}g\otimes\partial f, D^{0,1}R^{\det}_{\Theta}\rangle_{\omega}
+\langle D^{0,1}R^{\det}_{\Theta},D^{0,1}\bar{\partial}\bar{f}\otimes\partial\bar{g}\rangle_{\omega}\Big),
\end{split}
\end{equation}
where $\{e_k\}_{k=1}^{n}$ is an orthonormal frame for $T^{1,0}M$ with respect to $\langle \cdot, \cdot\rangle_{\omega}.$
\end{theorem}
The metric $\Theta$ enters the definition of the Bergman projection
and the Toeplitz operators only through the volume form $dv_\Theta$.
It appears in \eqref{eq:c2} through $\Rdeter$ and in
\eqref{eqn:main} through $\Rdeter$ and its covariant derivative
with respect to $\omega$.

 Following \cite{chinyubtstar}, we call the case $\Theta=\omega$ the polarized case. In this case, $R^{\det}_\Theta=\mathrm{Ric}_\omega$ and $\hat r=r$. Ma and Marinescu \cite{mamabtqkahler} compute the coefficients in the setting of the line bundle $L$ tensor with a Hermitian vector bundle $E$ for the polarized $M$.  In this case, they computed the first three coefficients $C_0(f,g),\,C_1(f,g)$ and $C_2(f,g)$  for $f,  g\in\cC^\infty(M,\operatorname{End}(E))$ and $C_2(f,g)$ for $f, g\in\cC^\infty(M)$. For more general setting on symplectic manifolds see \cite{MA20081756} and \cite{Ma2008ToeplitzOO}.
On K\"ahler manifolds, when $\Theta\neq \omega$, one can reduce the case to the polarized case twisted with a trivial line bundle $L'$ by equipping the trivial line bundle the Hermitian metric  of $L'$ via $|\mathbf{1}_{L'}|_{h^{L'}}^2=\frac{V_{\Theta}}{V_\omega}=\frac{dv_\Theta}{dv_\omega}$. 

The identification \begin{equation*}
    \begin{split}
        L^2(M,L^k,dv_\Theta)&\longrightarrow L^2(M,L^k\otimes L',dv_\omega)\\
        u&\longmapsto u\otimes1_{L'}
    \end{split}
\end{equation*} preserves the $L^2$ inner products and the spaces of holomorphic sections. It therefore identifies the Bergman projections and the corresponding Toeplitz operators. This is equivalent to absorbing the volume ratio into the Hermitian metric of the twisting bundle, as in \cite{mamabtqkahler}*{Remark~0.5} and \cite{mamarinescubook}*{Section~4.1.9}, see also \cite{chinyubtstar}*{Remark~1.7}.

Furthermore, we generalize our computation on $C_3$ to the case of twisting any line bundle by the aforementioned observation. Let $(E,h^E)$ be a Hermitian holomorphic line bundle over $M$. We consider the Toeplitz operators on $L^k\otimes E$ defined via the metric $(h^L)^k\otimes h^E$ and the volume form $dv_\omega$, we obtain:

\begin{corollary}\label{Corollary}
Let $M$ be a compact K\"ahler manifold, and $L$ be a positive line bundle over $M$ with the same notation as above. Let $(E,h^E)$ be a Hermitian holomorphic line bundle over $M$. For $p\in M$, let $U$ be a trivializing neighborhood of $E$ containing $p$, and let $\mathbf{1}_{E|_U}$ be a local holomorphic frame of $E$ over $U$. 
Write
\[ \left|\mathbf{1}_{E|_U}\right|_{h^E}^2=e^{-\varphi},\qquad\varphi\in\mathcal{C}^{\infty}(U,\mathbb{R}),\]
and denote the curvature of $E$ by
\[R^E=-\bar{\partial}\partial\varphi.\]

Then the fourth coefficient of this setting is given by:
\begin{equation}\label{eq:corollary}
\begin{split}
C_{3}(f,g)=&-\frac{1}{48\pi^{3}}\langle (D^{1,0})^{2}\partial f,(D^{1,0})^{2}\partial\bar{g}\rangle_{\omega}
+\frac{1}{32\pi^{3}}\langle R,D^{0,1}\bar{\partial}\bar{f}\widetilde{\otimes}D^{1,0}\partial \bar{g}\rangle_{\omega}\\&
-\frac{1}{8\pi^{3}}\bigg\{\Big(\sum_{k=1}^n\langle D^{0,1}\bar{\partial}g(\overline{e_{k}})\otimes D^{1,0}\partial f(e_{k}),Ric_{\omega}-R^E\rangle_{\omega}\Big)
\\&\,\,\qquad\qquad\qquad\qquad\qquad\qquad\,\,\,\,\,\,\,\,\,+\langle (Ric_{\omega}-R^E)^2,\bar{\partial}\bar{f}\wedge\partial \bar{g}\rangle_{\omega}\bigg\}\\&
-\frac{1}{16\pi^{3}}\bigg(\langle D^{0,1}\bar{\partial}g\otimes\partial f, D^{0,1}(Ric_{\omega}-R^E)\rangle_{\omega}
\\&\,\,\,\,\,\,\,\,\,\,\,\qquad\qquad\qquad\qquad\quad+\langle D^{0,1}(Ric_{\omega}-R^E),D^{0,1}\bar{\partial}\bar{f}\otimes\partial\bar{g}\rangle_{\omega}\bigg).
\end{split}
\end{equation}
\end{corollary}

The corollary follows by working locally near an arbitrary point $p\in M$. If $|\mathbf{1}_{E|_U}|_{h^E}^2=e^{-\varphi}$ on a trivializing neighborhood $U$ of $E$, we define
\(
\Theta_U=e^{-\varphi/n}\omega,
\)
so that
\(
R_{\Theta_U}^{\det}=Ric_\omega-R^E.
\)
Since the coefficient $C_3(f,g)(p)$ is determined by the local computation of the asymptotic expansion of the coefficients of the Toeplitz operators, the above local choice is sufficient. We refer to Remark~\ref{coroproof} for more details.
\section{Preliminaries}\label{chapter:preliminaries}
In this section, we give details of the notations that appear in the main theorem. Recall that $M$ is a compact K\"ahler manifold with a smooth Hermitian metric $\langle\cdot,\cdot\rangle$ on $T^{1,0}M$. Consider the complexified tangent bundle $\mathbb{C}TM$. By requiring the orthogonality of $T^{1,0}M$ and $T^{0,1}M$, we extend the smooth Hermitian metric to $\mathbb{C}TM$. Further, this metric also induces a Hermitian metric on $\Lambda^{p,q}T^{*}M\otimes\Lambda^{s,t}T^{*}M.$ The Hermitian metric induces a real two form on $M$, denoted by $\Theta.$

Let $L$ be a positive Hermitian line bundle over $M$. We assume $L$ has a smooth Hermitian fiber metric denoted by $h^{L}$. Let $\phi$ be a local weight of this metric. That is, if $s(x)$ is a local trivializing section of $L$ on an open set $D\subset M$, then the pointwise norm is $$|s(x)|^{2}=|s(x)|^{2}_{h^{L}}=e^{-2\phi(x)},\ \phi\in \cC^{\infty}(D,\mathbb{R}).$$
The Chern curvature of the line bundle is denoted by $R^{L}$, we have 

\begin{equation}\label{eqn:canonicalcurvaturelocalform}
    R^{L}=2\partial\bar{\partial}\phi
\end{equation}
in terms of local weight. 
We define the curvature operator $\dot{R^{L}}\in \operatorname{End}(T^{1,0}M)$ with respect to the Hermitian metric $\langle\,\cdot\,,\,\cdot\,\rangle$ induced by $\Theta$ by
$$ \langle \dot{R}^L(U),V\rangle=R^L(U,\overline{V}),\quad U,V\in T^{1,0}M.
$$
The line bundle $L$ is positive is equivalent to say that the operator $\dot{R^{L}}$ is positive definite. The curvature induces K\"ahler form $\omega$ on $M$, satisfying
\begin{equation}\label{eq:polarizedmetric}
    \omega =\frac{\sqrt{-1}}{2\pi}R^L,
\end{equation}
which induces a smooth Hermitian metric on $\mathbb{C}TM$ denoted by $\langle\cdot,\cdot\rangle_{\omega}.$ The extension of this Hermitian metric to $\Lambda^{p,q}T^{*}M\otimes\Lambda^{s,t}T^{*}M$ also denoted by $\langle\cdot,\cdot\rangle_{\omega}$. The Hermitian pairings are linear in the first argument and conjugate-linear in the second. We point out that we have two different metrics on $T^{1,0}M$. More precisely, in local holomorphic coordinates $(z_{1},\dots,z_{n})$, we have 
\begin{equation}\label{thetametric}
    \Theta=\sqrt{-1}\sum_{i,j=1}^n\Theta_{ij}d\zi\wedge d\bzj,
\end{equation}
\begin{equation}\label{omegametric}
    \omega=\sqrt{-1}\sum_{i,j=1}^n\omega_{ij}d\zi\wedge d\bzj,
\end{equation}
where 
\begin{equation}
    \Theta_{ij}=\langle\frac{\parital}{\partial \zi},\frac{\partial}{\partial \zj}\rangle
\end{equation}

and 
\begin{equation}\label{eq:polarizedmetriccoefficients}
    \omega_{ij}=\langle\frac{\partial}{\partial \zi},\frac{\partial}{\partial \zj}\rangle_{\omega}.
\end{equation}
Put $h=(h_{jk})_{j,k=1}^{n}$, where $h_{jk}=\omega_{kj}$ for $j,k=1,\dots,n.$ On the other hand, $\langle d\zi,d\zj\rangle_{\omega}=h^{ij}$, $h^{-1}=(h^{jk})_{j,k=1}^{n}$ is the inverse matrix of $h$. The complex Laplacian with respect to $\omega$ is defined by 
\begin{equation}\label{eq:laplaciancoefficients}
    \Delta_{\omega}=-2\displaystyle\sum_{j,k}^{n}h^{jk}\frac{\p{2}}{\pzj\pbzk}.
\end{equation}
Besides, by choosing a local holomorphic coordinate at $p$, we put 
\begin{equation}
    \Delta_{0}=\sum_{j=1}^{n}\frac{1}{\lambda_{j}}\frac{\parital^{2}}{\parital z_{j}\parital\overline{z_{j}}}.
\end{equation} 
Here $2\lambda_1,\ldots,2\lambda_n$ are the eigenvalues of $\dot R^L(p)$ at the center $p$ of the coordinates used in
 \eqref{eqn:setting}. The coefficients of $\Delta_0$ are held fixed when differentiating.

The determinants of the metrics are denoted by
\begin{equation}
    V_{\Theta}=\det\left((\Theta_{ij})_{i,j=1}^{n}\right), \ V_{\omega}=\det\left((\omega_{ij})_{i,j=1}^{n}\right).
\end{equation}

The scalar curvature with respect to $\omega$ is 

\begin{equation}\label{eq:scalarcurvarure}
     r=\Delta_{\omega}\log V_{\omega}.
\end{equation}
We also put
\begin{equation}\label{eq:rhatscalar}
    \hat{r}=\Delta_\omega\log \V.
\end{equation}
The Chern curvature of the determinant line bundle of $T^{*1,0}M$ with respect to $\Theta$ is denoted by $R^{\det}_{\Theta}.$ We have
\begin{equation}\label{eq:rdetglobal}
    R^{\det}_{\Theta}=-\bar{\partial}\partial\log\V.
\end{equation}

Let $\theta=h^{-1}\partial h$ be the Chern connection matrix with respect to $\omega$, where $\theta_{ij}\in\Lambda^{1,0}T^{*}M$. The Chern curvature $R^{TM}_{\omega}$ is given by $$\bar{\partial} \theta=(\bar{\parital} \theta_{ij})_{i,j=1}^{n}\in \cC^{\infty}\left(\Lambda^{1,1}T^{*}M\otimes \text{End}(T^{1,0}M)\right).$$
Let $e_{1},\dots,e_{n}$ be an orthonormal frame of $T^{1,0}M$ with respect to $\omega,$ the Ricci curvature with respect to $\omega$ is defined by
\begin{equation}\label{eq:ricglobal}
Ric_{\omega}=-\mathrm{Tr} R^{TM}_\omega=-\sum_{j=1}^n\langle R^{TM}_{\omega}(\cdot,e_{j})\cdot,e_{j}\rangle_{\omega},
\end{equation}
where $\mathrm{Tr}$ denotes the trace in the endomorphism part. With this convention, $Ric_\omega$ is the Chern curvature of $K_M=\det \Lambda^{1,0}T^{*}M$ with the metric induced by $\omega$. Its sign is opposite to the usual convention in which the Ricci curvature is the curvature of $K_M^{-1}$.
Let $D^{0,1}$ be the $(0,1)$-component of the Chern connection induced by $\omega.$ 
$$D^{0,1}:\cC^{\infty}(M,\Lambda^{0,1}T^{*}M)\longrightarrow \cC^{\infty}(M,\Lambda^{0,1}T^{*}M\otimes\Lambda^{0,1}T^{*}M).$$
Let $z=(z_{1},\dots,z_{n})$ be a local holomorphic coordinate, put $A=(a_{ij})_{i,j=1}^{n}$ where $a_{ij}=\langle d\bzj,d\bzi\rangle_{\omega}$ for $i,j=1,\dots,n.$ Set $\mathcal{A}=A^{-1}\bar\parital A=(\alpha_{ij})_{i,j=1}^{n}$ where $\alpha_{ij}\in\Lambda^{0,1}T^{*}M.$ For $u=\sum_{k=1}^n u_{k}d\bzk$, we have $$D^{0,1}u=\sum_{j=1}^n\bar{\parital}u_{j}\otimes d\bzj+\sum_{j,k=1}^nu_{j}\alpha_{kj}\otimes d\bzk.$$ 
For a $(0,1)$-form $u$, $D^{0,1}u(\bar X,\bar Y)=(\nabla_{\bar{X}}u)(\bar{Y}).$ 
Notice that $D^{0,1}$ can be extended to $$\cC^{\infty}(M,(\Lambda^{0,1}T^{*}M)^{\otimes n})\longrightarrow \cC^{\infty}(M,(\Lambda^{0,1}T^{*}M)^{\otimes (n+1)})$$ by 
$\nabla_X (u\otimes v)=(\nabla_Xu)\otimes v+u\otimes (\nabla_Xv)$ for $u,v\in \cC^{\infty} (M,\Lambda^{0,1}T^{*}M)$ and $X\in \C TM$ inductively. Similarly, the $(1,0)$-component of the Chern connection denoted by $D^{1,0}$ can be extended to $\cC^{\infty}(M,(\Lambda^{1,0}T^{*}M)^{\otimes n}).$
By choosing a Hermitian metric on $T^{1,0}M$, we obtain an isomorphism between the bundles $T^{1,0}M$ and $\Lambda^{0,1}T^*M$. 
For a $(1,1)$-form $Q$, let $A_Q\in \operatorname{End}(T^{1,0}M)$ be defined by 
\begin{equation}\label{eq:isomof11formandoperator}
    Q(\bar{X},Y)=\innerproduct{A_Q Y}{X},\quad X,Y\in T^{1,0}M.
\end{equation}
Consequently, this gives an identification \begin{equation}\label{eq:isombetweenendand11form}
    \operatorname{End}(T^{1,0}M)\cong\Lambda^{0,1}T^*M\otimes\Lambda^{1,0}T^*M.
\end{equation}
By the identification, we also extend the definition of $D^{0,1}$ to $\cC^\infty(M,\Lambda^{1,1}T^*M)$ by $$D^{0,1}Q(\overline{X},\overline{Y},Z)=(\nabla_{\overline{X}}Q)(\overline{Y},Z)\,\quad \text{for}\,\, X,Y,Z\in T^{1,0}M.$$
Let $\{e_j\}_{j=1}^n$ be an orthonormal frame with respect to $\omega.$ We set 
\begin{equation}\label{eq:omegatrace}
    \mathrm{tr}_\omega Q:=\sum_{j=1}^nQ(\overline{e_j},e_j).
\end{equation}
With this convention, we can rewrite \eqref{eq:scalarcurvarure} and \eqref{eq:rhatscalar} as
\begin{equation}
    r=2\,\mathrm{tr}_\omega Ric_\omega,\qquad\hat{r}=2\,\mathrm{tr}_\omega\Rdeter.
\end{equation}
We denote by $R\in\cC^\infty\left(\Lambda^{1,1}T^{*}M\otimes \Lambda^{1,1}T^{*}M\right)$ the Chern curvature $R^{TM}_{\omega}$ identified under the isomorphism $$\cC^{\infty}(M,\Lambda^{1,1}T^{*}M\otimes\text{End}(T^{1,0}M)) \cong \cC^{\infty}(M,\Lambda^{1,1}T^{*}M\otimes\Lambda^{1,1}T^{*}M),$$
that is,
$$R(\ol{X},Y,\ol{Z},W)=\innerproduct{R^{TM}_\omega(\ol{X},Y)W}{Z}.$$

\begin{definition}
Let $$\tau:\Lambda^{0,1}T^{*}M\otimes \Lambda^{0,1}T^{*}M\otimes \Lambda^{1,0}T^{*}M\otimes \Lambda^{1,0}T^{*}M\rightarrow \Lambda^{0,1}T^{*}M\otimes \Lambda^{1,0}T^{*}M\otimes \Lambda^{0,1}T^{*}M\otimes \Lambda^{1,0}T^{*}M$$ be the bundle isomorphism that interchanges the two middle tensor factors. In matrix representation,  $\tau$ acts as the matrix 
$I_n\otimes S_{n,n}\otimes I_n$, where $S_{n,n}(v\otimes w)=w\otimes v$,
\iffalse$$\begin{pmatrix}
1 & 0 & 0 & 0\\
0 & 0 & 1 & 0\\
0 & 1 & 0 & 0\\
0 & 0 & 0 & 1
\end{pmatrix}$$\fi
on each fiber. 
\end{definition}

\begin{definition}
Let $\mathbf{v}=v_1\otimes v_2 \in\Lambda^{0,1}T^{*}M\otimes \Lambda^{0,1}T^{*}M$ and $\mathbf{w}=w_1\otimes w_2\in\Lambda^{1,0}T^{*}M\otimes \Lambda^{1,0}T^{*}M.$ We define $\mathbf{v}\,\widetilde{\otimes}\,\mathbf{w}:=\tau(\mathbf{v}\otimes\mathbf{w}).$
\end{definition}
\begin{example}
    Let $f, g$ be smooth functions on $M$, with the notation we defined above,  we have $$D^{1,0}\partial f\in\Lambda^{1,0}T^{*}M\otimes \Lambda^{1,0}T^{*}M,$$ $$D^{0,1}\pb g\in\Lambda^{0,1}T^{*}M\otimes \Lambda^{0,1}T^{*}M,$$ and $$D^{0,1}\pb g\,\widetilde{\otimes}\,D^{1,0}\partial f\in \Lambda^{0,1}T^{*}M\otimes \Lambda^{1,0}T^{*}M\otimes \Lambda^{0,1}T^{*}M\otimes \Lambda^{1,0}T^{*}M.$$
    
\end{example}
For $D^{1,0}\partial f$ and $D^{0,1}\pb g$, the evaluation at a vector means contraction in the first argument, that is, for any $X\in T^{1,0}M$
$$D^{1,0}\partial f(X)=D^{1,0}\partial f(X,\,\cdot\,\,),\qquad D^{0,1}\pb g(\ol{X})=D^{0,1}\pb g(\ol{X},\,\cdot\,).$$
Recall that $R^{\det}_{\Theta}$ and $Ric_{\omega}$ are $(1,1)$-forms on $T^{1,0}M$.
The local holomorphic coordinates $\{z_1,\cdots,z_n\}$ induce a frame $\{dz_1,\cdots,dz_n\}$ on $\Lambda^{1,0}T^*M$ satisfying $\innerproduct{dz_i}{dz_j}=h^{ij}.$ We identify $d\ol z_i\wedge dz_j$ with $d\ol z_i\otimes dz_j$ and use the same notation for a $(1,1)$-form and its tensor representative.
%Let $\{f^i\}_{i=1}^n$ and $\{\overline{f^i}\}_{i=1}^n$ be orthonormal frames of $\Lambda^{1,0}T^{*}M$ and $\Lambda^{0,1}T^{*}M$, respectively.
With respect to this frame, the curvature forms can be written as
\begin{equation}\label{eq:rdetriclocalindex}
    \begin{split}
    R^{\det}_{\Theta}&=\sum_{i,j=1}^n [R^{\det}_{\Theta}]_{ij}d\bzi\otimes d\zj,\\
    Ric_{\omega}&=\sum_{i,j=1}^n[Ric_{\omega}]_{ij}d\bzi\otimes d\zj
    \end{split}
\end{equation}
for some coefficients $[R^{\det}_{\Theta}]_{ij}$ and $ [Ric_{\omega}]_{ij}$. For $(1,1)$-forms $Q$ and $P$, we define $Q\circ P$ by $A_{Q\circ P}=A_Q\circ A_P,$
and write $Q^2=Q\circ Q$. In local coordinates, this gives the following formulas.
\begin{equation}\label{eq:rdet2ric2localindex}
    \begin{split}
     (R^{\det}_{\Theta})^{2}&=\sum_{i,j,a,b=1}^nh^{ab}[R^{\det}_{\Theta}]_{ia}[R^{\det}_{\Theta}]_{bj}d\bzi\otimes d\zj,\\
      (Ric_{\omega})^{2}&=\sum_{i,j,a,b=1}^nh^{ab}[Ric_{\omega}]_{ia}[Ric_{\omega}]_{bj}d\bzi\otimes d\zj,\\
      Ric_\omega\circ\Rdeter&=\sum_{i,j,a,b=1}^nh^{ab}[Ric_\omega]_{ia}[\Rdeter]_{bj}d\bzi\otimes d\zj.
      \end{split}
\end{equation}
which represent the $(1,1)$-forms corresponding to the compositions of these operators.

We close this section by recalling the localization technique that we used to compute the coefficients locally. Recall that $dv_M=dv_\Theta=\frac{\Theta^n}{n!}$. In local holomorphic coordinates $z_j=x_{2j-1}+ix_{2j}$, $j=1,\ldots,n$, we have
\begin{equation}\label{eq:dlambda}
    dv_\Theta=V_\Theta\,d\lambda,
\quad
dv_\omega=V_\omega\,d\lambda,\quad
\text{where}\ \
d\lambda
=
\bigwedge_{j=1}^n
(i\,dz_j\wedge d\ol z_j)
=
2^n dx_1\cdots dx_{2n},
\end{equation} The inner products on $\cC^\infty_{0}(M,L^{k})$ and $\cC^\infty_{0}(M)$ are denoted by $(\cdot|\cdot)_{k}$ and $(\cdot|\cdot)$ respectively. Let $s$ be a local trivializing section of $L$ on an open set $D\subset M$ with $|s|_{h^{L}}^{2}=e^{-2\phi}$. Then, for $x\in D$, $s^{k}(x):=s(x)^{\otimes k}$ is a local trivializing section of $L^{k}$ on $D$. Note that we have the identification between $\cC^\infty (D,L^{k})$ and $\cC^\infty(D)$:
\begin{align*}
   \cC^\infty(D,L^{k})&\longleftrightarrow\cC^\infty(D)\\
    u=s^{k}\widetilde{u}&\longleftrightarrow \widehat{u}.
\end{align*}
where $\widehat{u}:=\widetilde{u}e^{-k\phi}$ (and similarly $\widehat{v}:=\widetilde{v}e^{-k\phi}$), we have for
$u=s^{k}\widetilde{u}, v=s^{k}\widetilde{v}\in\cC^\infty_{0}(D,L^{k})$,
\begin{equation*}
(u|v)_{k}=(\widehat{u}|\widehat{v})
         =\int_{M}\widetilde{u}\overline{\widetilde{v}}e^{-2k\phi}dv_{M}(x).
\end{equation*}

The main objects under consideration are compositions of Toeplitz operators. Our computation proceeds by localizing the Schwartz kernels associated with these Toeplitz operators.

Let $\toe{f}(x,y)\in\cC^\infty(M\times M, \text{Hom}(L^{k}_{y},L^{k}_{x}))$ be the Schwartz kernel of $\toe{f}$. By choosing a local trivializing section $s$ of $L$ on $D\subset M$, we have $$\toe{f}(x,y)=s(x)^{k}\toe{f,s}(x,y)s^{*}(y)^{k},$$ where $\toe{f,s}(x,y)\in\cC^\infty(D\times D).$ Hence, the action of Toeplitz operators on test functions can be realized locally by

\begin{align*}
(\toe{f}u)(x)&=s(x)^{k}\int_{M}\toe{f,s}(x,y) \langle u(y),s^{*}(y)^{k}\rangle dv_{M}(y)\\
&=s(x)^{k}\int_{M}\toe{f,s}(x,y)\widetilde{u}(y)dv_{M}(y),
\end{align*}
where $u=s^{k}\widetilde{u}$ and $\widetilde{u}\in\cC^\infty_{0}(D).$
If $x=y$, we have $$\toe{f}(x,x)=s(x)^{k}\toe{f,s}(x,x)s^{*}(x)^{k}=\toe{f,s}(x,x)$$ for $x\in D.$ Therefore, $\toe{f,s}(x,x)$ is independent of the choice of the local section $s\in \cC^{\infty}(D,L)$. We call $\toe{f,s}(x,x)$ the \textit{kernel of Berezin--Toeplitz quantization on the diagonal with symbol $f$} and denote it by $\toe{f}(x).$ 

\section{Asymptotic expansion of Bergman kernels and Toeplitz operators}
This section provides the preliminaries required for the proof of Theorem \ref{thm:main}. We summarize some definitions and results following \cite{chinyubtstar}, which will be repeatedly used in the next section. For any $p\in M$, we can choose a local holomorphic coordinate $\{z_{1},\dots,z_{n}\}$ around $p\in D$, where $D$ is an open neighborhood of $p.$ Without loss of generality, we can identify $p$ to the origin, that is $z(p):=(z_{1}(p),\dots,z_{n}(p))=0.$ By choosing a local trivializing section $s(z)$ for the positive line bundle $L$, there exists $\phi\in\cC^\infty(D,\mathbb{R})$ such that $|s^{k}(z)|_{h^{L^k}}^{2}=e^{-2k\phi(z)}.$ Fix a sufficiently large finite integer \(N_0\), by choosing local holomorphic coordinates and a local holomorphic frame of \(L\), we may arrange the following normalization up to order \(N_0\), see \cite{Ruan}*{Section~2}:
\begin{align}\label{eqn:setting}
    &z(p)=0,\\
    &\phi(z)=\sum_{i=1}^{n}\lambda_{i}|z_{i}|^{2}+\phi_{1}(z),\notag\\
    &\phi_{1}(z)=O(|z|^{4}), \text{for}\ |\alpha|+|\beta|\leq N_0,\ \frac{\parital^{|\alpha|+|\beta|}\phi_{1}}{\parital z^{\alpha}\parital \overline{z^{\beta}}}(0)=0\ \text{if}\  |\alpha|\leq1\ \text{or}\ |\beta|\leq1,\notag\\
    &\Theta(z)=\sqrt{-1}\sum_{i=1}^{n}dz_{i}\wedge d\overline{z_{i}}+O(|z|).\notag
\end{align}
In these coordinates, the eigenvalues of $\dot R^L(p)$ are
$2\lambda_1,\ldots,2\lambda_n$.

\begin{theorem}\label{thm:bergman}\cite{chinyubtstar}
In the above setting, we have
\begin{equation}
    e^{-k\phi(z)+k\phi(w)}\bg_{s}(z,w)\equiv e^{ik\Psi(z,w)}b(z,w,k) \mod O(k^{-\infty})\ \text{on}\ D\times D,
\end{equation}
where $b(z,w,k)\in\cC^\infty(D\times D)$ is properly supported and 
\begin{align}\label{eq:biproperties}
    &b(z,w,k)\equiv\sum_{i=0}^{\infty}k^{n-i}b_{i}(z,w) \mod O(k^{-\infty})\ \text{on}\ D\times D,\\
    &b_{i}(z,w)\in\cC^\infty(D\times D)\ \text{for}\ i\in\mathbb{N}_{0},\notag\\
    &\overline{\parital_{z}}b_{i}(z,w)\ \text{and}\ \partial_{w}b_{i}(z,w)\ \text{vanish to infinite order at}\ z=w,\ \text{for all}\ i\in\mathbb{N}_{0},\notag
\end{align}
$\Psi(z,w)\in\cC^\infty(D\times D)$ satisfies
\begin{align}\label{eqn:phasefunctionproperties}
    &\Psi(z,w)=-\overline{\Psi(w,z)},\\
    &\operatorname{Im}\Psi(z,w)\geq c|z-w|^{2}\ \text{for some}\ c>0,\notag\\
    &\Psi=0\ \text{if and only if}\ z=w.\notag
\end{align}
Furthermore, given point $p\in M$ and a local holomorphic coordinate $\{z_{1},\dots,z_{n}\}$ with $z(p)=0$, we have 
\begin{equation}\label{eqn:phasefunctionexpansion}
    \Psi(z,w)=\sqrt{-1}\left(\phi(z)+\phi(w)-2\underset{\underset{|\alpha|+|\beta|\leq N,}{\alpha,\beta\in\mathbb{N}^n_{0}}}{\sum}\frac{\parital^{|\alpha|+|\beta|}\phi}{\parital z^{\alpha}\parital\overline{z}^{\beta}}(0)\frac{z^{\alpha}}{\alpha!}\frac{\overline{w}^{\beta}}{\beta!}\right)+O(|(z,w)|^{N+1}),
\end{equation}
for every $N\in\mathbb{N}_{0}.$
\end{theorem}

Let $f$ be a smooth function on $M$. By  \eqref{eqn:defoftoeplitz} and Theorem \ref{thm:bergman}, the Schwartz kernel of the Toeplitz operator can be written as follows:
\begin{equation}\label{eqn:toeplitz}
    e^{-k\phi(z)+k\phi(w)}\toe{f,s}(z,w)
    \equiv\int_{D}
    e^{ik(\Psi(z,u)+\Psi(u,w))}b(z,u,k)f(u)b(u,w,k)dv_{M}(u)\ \mod O(k^{-\infty}).
\end{equation}

The integral in \eqref{eqn:toeplitz} is an oscillatory integral with complex phase $\Psi(z,u)+\Psi(u,w).$ Let $x_{i}, y_{i}, \alpha_{i}$ for $i=1,\cdots,2n$ be the real coordinates defined as follows:
\begin{align*}
    &z_{j}=x_{2j-1}+\sqrt{-1}x_{2j},\\
    &w_{j}=y_{2j-1}+\sqrt{-1}y_{2j},\\
    &u_{j}=\alpha_{2j-1}+\sqrt{-1}\alpha_{2j},
\end{align*}
for $j=1,\cdots,n.$
Define
\begin{equation*}
F(x,\alpha,y):=i\bigl(\Psi(z,u)+\Psi(u,w)\bigr).
\end{equation*}
By the properties of $\Psi(z,w)$ in \eqref{eqn:phasefunctionproperties}, it satisfies
$F(x,\alpha,x)\le 0$ and $F(x,x,x)=0$.
From \eqref{eqn:phasefunctionexpansion} we have
$$d_{\alpha}F(x,\alpha,y)\big|_{x=\alpha=y}=0,$$
and in the local coordinates satisfying \eqref{eqn:setting}, we have
$$\left.\det\left(\frac{\partial^{2}F}{\partial\alpha_{j}\partial\alpha_{k}}\right)_{j,k=1}^{2n}\right|_{x=\alpha=y=0}
=2^{2n}(\det\dot{R}^{L}(0))^{2}\neq0.$$
Since $p$ is arbitrary, the Hessian of $F$ with respect to $\alpha$ is non-degenerate on the diagonal. Thus, $x=\alpha=y$ is a non-degenerate real critical point of $F(x,\alpha,y)$, and the stationary phase formula of Melin–Sj\"ostrand \cite{melinsjorfiocomplexphase}
applies to compute the integral \eqref{eqn:toeplitz}, i.e. the kernel of the Toeplitz operators.

\begin{theorem}\cite{chinyubtstar}
In the same setting as in Theorem \ref{thm:bergman}, we have
\begin{equation}
    e^{-k\phi(z)+k\phi(w)}\toe{f,s}(z,w)\equiv e^{ik\Psi(z,w)}b_{f}(z,w,k) \mod O(k^{-\infty})\ \text{on}\ D\times D,
\end{equation}
where $b_{f}(z,w,k)\in\cC^\infty(D\times D)$ is properly supported and 
\begin{align}\label{eqn:bjf}
    &b_{f}(z,w,k)\equiv\sum_{i=0}^{\infty}k^{n-i}b_{i,f}(z,w) \mod O(k^{-\infty})\ \text{on}\ D\times D,\\
    &b_{i,f}(z,w)\in\cC^\infty(D\times D)\ \text{for}\ i\in\mathbb{N}_{0},\notag\\
    &\overline{\parital_{z}}b_{i,f}(z,w)\ \text{and}\ \partial_{w}b_{i,f}(z,w)\ \text{vanish to infinite order at}\ z=w,\ \text{for all}\ i\in\mathbb{N}_{0},\notag
\end{align}
$\Psi(z,w)\in\cC^\infty(D\times D)$ is same as \eqref{eqn:phasefunctionproperties}.
\end{theorem}

In particular, we consider the diagonal part of \eqref{eqn:toeplitz} by choosing $z=w$, then we have:
\begin{equation}\label{eqn:toeplitzatz}
    \toe{f}(z):=\toe{f,s}(z,z) 
    \equiv\int_{D}
    e^{ik(\Psi(z,u)+\Psi(u,z))}b(z,u,k)f(u)b(u,z,k)dv_{M}(u) \mod O(k^{-\infty}).
\end{equation}

\begin{corollary}\label{thm:toecomposition}
As the same setting above, let $f$ and $g$ be smooth functions on $M$. The integral kernel of the composition of Toeplitz operators is as follows
\begin{align}\label{eqn:toecomposition}
        &(\toe{f}\circ\toe{g})(z)
        \\ &\equiv\int_{D}e^{ik(\Psi(z,w)+\Psi(w,z))}b_{f}(z,w,k)b_{g}(w,z,k)dv_{M}(w) \mod O(k^{-\infty})\notag
        \\ &\equiv\sum_{i=0}^{\infty}b_{i,f,g}k^{n-i} \mod O(k^{-\infty}),\notag
\end{align}
where $b_{i,f,g}$ is smooth function on $M$ for $i=0,1,\cdots.$
\end{corollary}

We now state the classical version of the stationary phase formula due to H\"ormander~\cite{hormanderpde1} which will be intensively applied in the computation of \eqref{eqn:toeplitzatz} and \eqref{eqn:toecomposition}.
    \begin{theorem}\label{thm:hormander}
Let $D$ be an open set in $\R^{2n}$, let $K\subset D$ be a compact set and $N\in\mathbb{N}$. Let $u$ be a compactly supported smooth function on $K$ and $F$ a smooth function on $D$ such that $\operatorname{Im} F\ge0$ in $D$, $\operatorname{Im}F(0)=0$, $F'(0)=0$,  $\det(F''(0))\neq0$ and $F'(x)\neq0$ for $x\in K\setminus\{0\}$, then
\begin{equation}\label{eqn:stationaryphaseformula}
\begin{split}
    \Bigg|\int_{D}e^{ik F(z)}u(z)\V(z) d\lambda(z)-2^ne^{ik F(0)}\det&\left(\frac{k F''(0)}{2i\pi}\right)^{-\frac{1}{2}}\sum_{j< N}k^{-j}L_{j}u\Bigg|\\
    &\leq Ck^{-N}\sum_{|\alpha|\leq2N}\sup|\partial^{\alpha}_{x}u|, k\geq1,    \end{split}
\end{equation}
    Here $C$ is bounded when $F$ remains in a bounded set in $\cC^\infty (D)$, and $\frac{|x|}{|F'(x)|}$ has a uniform bound. $L_{j}$ is a differential operator defined by 
    \begin{equation}
        L_{j}u=\underset{\underset{2\nu\geq3\mu}{\nu-\mu=j}}{\sum}i^{-j}2^{-\nu}\left(\langle F''(0)^{-1}D,D\rangle^{\nu}\frac{(h^{\mu} V_{\Theta}u)}{\nu!\mu!}\right)(0)
    \end{equation}
    where
\begin{equation}
    h(x)=F(x)-F(0)-\frac{1}{2}\langle F''(0)x,x\rangle
\end{equation}
and
\begin{equation}
    D=\begin{pmatrix}-i\partial_{x_{1}}\\-i\partial_{x_{2}}\\\vdots\\-i\partial_{x_{2n}}\end{pmatrix}.
\end{equation}
\end{theorem}

In the same setting as above \eqref{eqn:setting}, we compute \eqref{eqn:toeplitzatz} at $z=0$ using Theorem \ref{thm:hormander}. The integral is
\begin{equation}\label{eqn:toeplitzat0}
    \toe{f}(0):=\toe{f,s}(0,0)
    \equiv\int_{D}
    e^{ik(\Psi(0,u)+\Psi(u,0))}b(0,u,k)f(u)b(u,0,k)\V (u)d\lambda(u)\ \mod O(k^{-\infty}).
\end{equation}
Let $F(u)=\Psi(0,u)+\Psi(u,0)$ in \eqref{eqn:stationaryphaseformula}, we have
\begin{equation}
\begin{split}
    \toe{f}(0)=(2\pi)^{n}(\det\dot{R^{L}})^{-1}(0)
    \sum_{j=0}^{N}k^{n-j}\left(\underset{\underset{\underset{\underset{s+t=j-m}{\nu\geq2\mu}}{\nu-\mu=m}}{0\leq m\leq j}}{\sum}(-1)^{\mu}2^{-m}\frac{\Delta_{0}^{\nu}(\phi_{1}^{\mu}V_{\Theta}fb_{s}(0,z)b_{t}(z,0))(0)}{\nu!\mu!}\right)\\
    +O(k^{n-N-1}),\quad k\to\infty.
\end{split}
\end{equation}
By \eqref{eqn:bjf}, we have the following recurrence relation of the coefficients of the asymptotic expansion of Toeplitz operators
\begin{theorem}\label{thm:bjfrecurrence}
\begin{equation}\label{eq:bifrecurrence}
    b_{i,f}(0)=(2\pi)^{n}(\det\dot{R^{L}})^{-1}(0)\cdot\underset{\underset{\underset{\underset{s+t=i-m}{\nu\geq2\mu}}{\nu-\mu=m}}{0\leq m\leq i}}{\sum}(-1)^{\mu}2^{-m}\frac{\Delta_{0}^{\nu}(\phi_{1}^{\mu}V_{\Theta}fb_{s}(0,z)b_{t}(z,0))(0)}{\nu!\mu!}
\end{equation}
for all $i=0,1,\cdots.$
\end{theorem}
For each fixed order of the asymptotic expansion, the normalization in \eqref{eqn:setting} is understood to hold up to a sufficiently high finite order.
For detailed results concerning $b_{0,f}, b_{1,f}$, and $b_{2,f}$, we refer the reader to \cite{chinyubtstar}*{Theorem 1.4}.
With Theorem \ref{thm:bjfrecurrence}, we can work on the composition of the Toeplitz operators similarly. Let $z=0$ in Corollary \ref{thm:toecomposition}, by applying Theorem \ref{thm:hormander} the coefficients of the expansion of the integral in \eqref{eqn:toecomposition} can be written as
\begin{corollary}
\begin{equation}\label{eqn:bjfg}
b_{i,f,g}(0)=(2\pi)^{n}(\det\dot{R^{L}})^{-1}(0)\cdot\underset{\underset{\underset{\underset{s+t=i-m}{\nu\geq2\mu}}{\nu-\mu=m}}{0\leq m\leq i}}{\sum}(-1)^{\mu}2^{-m}\frac{\Delta_{0}^{\nu}(\phi_{1}^{\mu}V_{\Theta}b_{s,f}(0,z)b_{t,g}(z,0))(0)}{\nu!\mu!}
\end{equation}
for all $i=0,1,\cdots.$
\end{corollary}
To derive the recurrence relation for the coefficients of the star product, we first compare the kernels of the remainder in Theorem \ref{m.sch}. Let
$$R_k:=T_f^{(k)}T_g^{(k)}
-\sum_{j=0}^N k^{-j}T_{C_j(f,g)}^{(k)}.$$
Since $R_k=\Pi^{(k)}\circ R_k\circ\Pi^{(k)}$, the reproducing property of the Bergman kernel and the Cauchy--Schwarz inequality give 
\begin{equation}
    |R_k(x,x)|\leq\|R_k\||\Pi^{(k)}(x,x)|=O(k^{n-N-1})
\end{equation}
uniformly for $x\in M,$ where we have used \eqref{eqn:btstarproductestimation} and the fact that $\Pi^{(k)}(x,x)=O(k^n)$. Comparing the coefficient of $k^{n-N}$ in the diagonal of the kernel expansion, we obtain

\begin{equation}
    b_{N,f,g}=\sum_{j=0}^N
b_{N-j,C_j(f,g)},\quad N\geq0,
\end{equation}
and $b_{0,h}=b_0\cdot h.$
Since \(C_0(f,g)=fg\) and \(b_{0,h}=b_0\cdot h\), it follows that, for \(N\geq1\),

\[
b_{0,C_N(f,g)}
=
b_{N,f,g}-b_{N,fg}
-\sum_{j=1}^{N-1}b_{N-j,C_j(f,g)}.
\]
Since \(b_0>0\), the coefficients \(C_N\) are uniquely determined by the above recurrence relation.

\section{Proof of Theorem \ref{thm:main}}
To derive \eqref{eqn:main} in Theorem \ref{thm:main}, we compute each term in
\begin{equation}\label{eqn:b3recur}
b_{0,C_{3}(f,g)}=b_{3,f,g}-b_{3,fg}-b_{2,C_{1}(f,g)}-b_{1,C_{2}(f,g)}.
\end{equation}
Using the properties of Toeplitz operators, we can simplify this computation. For any $p\in M$, we choose local holomorphic coordinates centered at $p$ and a local holomorphic frame of $L$ as in \eqref{eqn:setting}.
By directly computing \eqref{eq:polarizedmetriccoefficients} and \eqref{eq:laplaciancoefficients}, we obtain:
\begin{lemma}\label{lemma:hijdeltaomega}
\begin{equation}\label{eq:hijhigherorderterms}
    h^{ij}=\frac{\pi}{\lambda_{i}}\delta^{ij}-\frac{\pi}{\lambda_{i}\lambda_{j}}\frac{\p{2}\phi_{1}}{\pzj\pbzi}+\sum_{k=1}^{n}\frac{\pi}{\lambda_{i}\lambda_{j}\lambda_{k}}\frac{\p{2}\phi_{1}}{\pzj\pbzk}\frac{\p{2}\phi_{1}}{\pzk\pbzi}+O(|z|^{6})
\end{equation}
\begin{multline}
    \Delta_{\omega}=\\
    -2\pi\sum_{j,k=1}^{n}\Big(\frac{1}{\lambda_{j}}\delta^{jk}\frac{\p{2}}{\pzj\pbzk}-\frac{1}{\lambda_{j}\lambda_{k}}\frac{\p{2}\phi_{1}}{\pzk\pbzj}\frac{\p{2}}{\pzj\pbzk}+\sum_{i=1}^n\frac{1}{\lambda_{i}\lambda_{j}\lambda_{k}}\frac{\p{2}\phi_{1}}{\pzi\pbzj}\frac{\p{2}\phi_{1}}{\pzk\pbzi}\frac{\p{2}}{\pzj\pbzk}\Big)\\+O(|z|^{5}).
\end{multline}
\end{lemma}
Let $\{e_j\}_{j=1}^n$ be an orthonormal frame of $T^{1,0}M$ with respect to $\innerproduct{\cdot}{\cdot}$ such that
$$e_j(z)=\sqrt{\frac{\pi}{\lambda_j}}\frac{\partial}{\partial z_j}+ O(|z|^2)$$
for $j=1,\dots,n.$
From \eqref{eq:rdetglobal}, \eqref{eq:ricglobal}, \eqref{eq:rdetriclocalindex}, \eqref{eq:rdet2ric2localindex} and \cite{chinyubtstar}*{Theorem 2.2} we have
\begin{lemma}\label{lemma:localcomputeofglobalfunction}
\begin{align}
    [R^{\rm{det}}_\Theta]_{ij}(0)&=-\frac{\partial^2 \log V_\Theta}{\overline{\partial z_i}\partial z_j} (0).\\
    [Ric_\omega]_{ij}(0)&=-\sum_{k=1}^n\frac{1}{\lambda_k}\frac{\partial^4 \phi}{\partial\overline{ z_k}\partial z_k\partial\overline{ z_i}\partial z_j}(0).\\
    [(R^{\rm{det}}_\Theta)^2]_{ij}(0)&=\sum_{k=1}^n\frac{\pi}{\lambda_k}\frac{\partial^2 \log V_\Theta}{\partial\overline{ z_i}\partial z_k}\frac{\partial^2 \log V_\Theta}{\partial\overline{ z_k}\partial z_j}(0).\\
    [(Ric_\omega)^2]_{ij}(0)&=\sum_{k,t,s=1}^n \frac{\pi}{\lambda_k\lambda_t\lambda_s}\frac{\partial^4\phi}{\partial\overline{z_k}\partial z_k\partial\overline{z_i}\partial z_t}\frac{\partial^4 \phi}{\partial\overline{z_s}\partial z_s\partial\overline{z_t}\partial z_j}(0).\label{eq:ricsquare}\\
    [Ric_\omega\circ\Rdeter]_{ij}(0)&=\sum_{k,s=1}^n\frac{\pi}{\lambda_k\lambda_s}\frac{\partial^4\phi}{\partial\overline{z_k}\partial z_k\partial \overline{z_i}\partial z_s}\frac{\partial^2 \log V_\Theta}{\partial\overline{z_s}\partial z_j}(0).
\end{align}
\end{lemma}
    Recall that from the isomorphism \eqref{eq:isombetweenendand11form}, we can regard the Chern curvature $R^{TM}_\omega$ as an element $R$ in $\Lambda^{1,1}T^*M\otimes \Lambda^{1,1}T^*M$, which is locally given by 
    \begin{equation}
        R=R_{ijkl}\,d\overline{z_i}\otimes dz_j\otimes d\overline{z_k}\otimes dz_l.
    \end{equation}
    For $X,Y\in T^{1,0}M$, we define the $(1,1)$-form $R^2$ by the following triple contraction: $$R^2(\overline{X},Y):=\sum_{a,b,c=1}^nR(\overline{X},e_a,\overline{e_b},e_c)R(\overline{e_a},e_b,\overline{e_c},Y).$$ The contractions are taken with respect to $\omega$, so the definition is independent of the choice of the local orthonormal frame with respect to $\omega$. Then from 
    \cite{chinyubtstar}*{Theorem 2.2} we have
    \begin{equation}\label{eq:rsquare}
        \begin{split}
            R_{ijkl}(0)&=\frac{1}{\pi}\frac{\partial^4 \phi}{\partial\overline{z_i}\partial z_j\partial\overline{z_k}\partial z_l}(0)\\
            [R^2]_{il}(0)&=\sum_{a,b,c=1}^{n}\frac{\pi}{\lambda_a\lambda_b\lambda_c}\frac{\partial^4\phi}{\partial\overline{z_i}\partial z_a\partial\overline{z_b}\partial z_c}\frac{\partial^4 \phi}{\partial\overline{z_a}\partial z_b \partial\overline{z_c}\partial z_l}(0).
        \end{split}
    \end{equation}
    Let $R\circ Ric_\omega$ and $R\circ\Rdeter$ be the $(1,1)$ forms defined by
    \begin{equation}
        \begin{split}
            (R\circ Ric_\omega )(\overline{X},Y)&=\sum_{a,b=1}^nR(\overline{X},Y,\overline{e_a},e_b)Ric_\omega(\overline{e_b},e_a),\\
            (R\circ \Rdeter)(\overline{X},Y)&= \sum_{a,b=1}^n R(\overline{X},Y,\overline{e_a},e_b)\Rdeter(\overline{e_b},e_a).
        \end{split}
    \end{equation}
    From Lemma \ref{lemma:localcomputeofglobalfunction}, we have
    \begin{equation}\label{eq:rricrrdetlocal}
        \begin{split}
            [R\circ Ric_\omega]_{ij}(0)&=-\sum_{a,b,k=1}^n \frac{\pi}{\lambda_k\lambda_a\lambda_b}\frac{\partial^4\phi}{\partial\overline{z_i}\partial z_j\partial\overline{z_a}\partial z_b}\frac{\partial^4\phi}{\partial\overline{z_k}\partial z_k\partial \overline{z_b}\partial z_a}(0),\\
            [R\circ\Rdeter]_{ij}(0)&=-\sum_{a,b=1}^n\frac{\pi}{\lambda_a\lambda_b}\frac{\partial^4\phi}{\partial\overline{z_i}\partial z_j\partial\overline{z_a}\partial z_b}\frac{\partial^2\log V_\Theta}{\partial\overline{z_b}\partial z_a}(0).
        \end{split}
    \end{equation}
From \eqref{eq:hijhigherorderterms} and direct computation, we get
\begin{lemma}\label{lemma:localcomputeforcoefficients}
    \begin{align}
        \langle(D^{1,0})^2\partial f,(D^{1,0})^2\partial\overline{g}\rangle_\omega(0)&=\pi^3\sum_{i,j,k=1}^n \frac{1}{\lambda_i\lambda_j\lambda_k}\frac{\partial^3 f}{\parital z_i\partial z_j\partial z_k}\frac{\partial^3 g}{\parital \overline{z_i}\partial \overline{z_j}\parital\overline{z_k}}(0).\\
        \innerproduct{R}{D^{0,1}\bar{\partial}\bar{f}\widetilde{\otimes}D^{1,0}\partial \bar{g}}(0)&=\pi^3 \sum_{i,j,s,t=1}^n\frac{1}{\lambda_i\lambda_j\lambda_s\lambda_t}\frac{\partial^4\phi}{\partial z_i\partial\overline{z_s}\partial z_j\partial\overline{z_t}}\frac{\partial^2 f}{\partial z_s\partial z_t}\frac{\partial^2 g}{\partial\overline{z_i}\partial\overline{z_j}}(0).\label{eq:rddfddg}\\
        \sum_{k=1}^n\innerproduct{D^{0,1}\bar\partial g(\overline{e_k})\otimes D^{1,0}\partial f(e_k)}{\Rdeter}(0)&=-\pi^3\sum_{i,j,k=1}^n \frac{1}{\lambda_i\lambda_j\lambda_k}\frac{\partial^2 \log V_\Theta}{\partial\overline{z_i}\partial z_j}\frac{\partial^2 f}{\partial z_i\partial z_k}\frac{\partial^2 g}{\partial\overline{z_k}\partial\overline{z_j}}(0).\label{eq:contractof2f2gwithrdeter}
    \end{align}

In addition, the values at $z=0$ of the forms
\[
D^{0,1}\Rdeter,\quad D^{0,1}Ric_\omega,\quad D^{0,1}\bigl(\overline{\partial}g\bigr)\otimes\partial f \;\in\; \Lambda^{0,1}T^*M \otimes \Lambda^{0,1}T^*M \otimes \Lambda^{1,0}T^*M
\]
are given by
\begin{align}
    D^{0,1}\Rdeter(0)&=-\sum_{i,j,k=1}^n\frac{\partial^3\log V_\Theta}{\partial \overline{z_i}\partial\overline{z_j}\partial z_k}(0)d\overline{z_i}\otimes d\overline{z_j}\otimes dz_k,\label{eq:d01rdeter}\\
    D^{0,1} Ric_\omega(0) &= -\sum_{i,j,k,l}^n\frac{1}{\lambda_l}\frac{\partial^5\phi}{\partial\overline{z_l}\partial z_l\partial\overline{z_i}\partial\overline{z_j}\parital z_k}(0)d\overline{z_i}\otimes d\overline{z_j}\otimes dz_k,\label{eq:d01ricomega}\\
    D^{0,1}\overline{\partial}g\otimes \partial f(0) &= \sum_{i,j,k=1}^n\frac{\partial^2 g}{\partial\overline{z_i}\partial\overline{z_j}}\frac{\partial f}{\partial z_k}(0)d\overline{z_i}\otimes d\overline{z_j}\otimes dz_k.\label{eq:d01dbargdf}
\end{align}

\end{lemma}
We also recall the off-diagonal expansion of the Bergman kernel.
\begin{lemma}\label{off-diagonal}
If $\chi_{1}$ and $\chi_{2}$ are smooth functions with compact supports on $M$ such that the intersection of $\supp{\chi_{1}}$ and $\supp{\chi_{2}}$ is empty, then $\chi_{1}\bg\chi_{2}=O(k^{-\infty})$ in the $L^2$ operator norm.
\end{lemma}
This follows from the global off-diagonal estimate in \cite{mamabtqkahler}*{(2.8)}, together with the volume argument in \cite{mamabtqkahler}*{Remark~0.5}. 

The separation of variables property of the Berezin--Toeplitz star product was established by Karabegov and Schlichenmaier in \cite{MR1868597} in the polarized case. Here we give a direct analytic proof of this property for a general Hermitian metric $\Theta$ by using the off-diagonal decay of the Bergman kernel and H\"ormander's $L^2$ estimate for $\bar\partial$.

\begin{lemma}[Separation of variables for the Berezin--Toeplitz star product]\label{lemma:main gap}
Let $M$ be a compact K\"ahler manifold, and $p\in M$. Suppose $f$ is anti-holomorphic near $p$, then for every $N\geq1$, $C_{N}(f,g)(p)=0$ for any $g\in\cC^\infty(M)$. That is, $(f\ast g)(p)=(fg)(p)$. Similarly, if $g$ is holomorphic near $p$, then for any $N\geq 1$, $C_{N}(h,g)(p)=0$ for any $h\in\cC^\infty(M)$, hence $(h\ast g)(p)=(hg)(p)$.
\end{lemma}
\begin{proof}
Suppose that $f$ is anti-holomorphic on a neighborhood $U$ of $p$. For any $g_0\in C^\infty(M)$, take $\rho\in \cC^\infty_0(U)$ such that $\rho\equiv1$ near $p$, and put $g=\rho g_0$. Since $C_j$ is a bidifferential operator, we have $C_j(f,g)(p)=C_j(f,g_0)(p).$
Therefore, it suffices to consider $g$ with $\supp g\Subset U$.

Let $\chi,\tilde\chi\in \cC_0^\infty(U)$ be real-valued cut-off functions with $0\leq\chi,\tilde\chi\leq1$ such that $\chi\equiv1$ on a neighborhood of $\supp g$ and $\tilde\chi\equiv1$ on a neighborhood of $\supp\chi$. Let $u,v\in L^2(M,L^k)$. We aim to show that, for every $N\in\mathbb{N}$, there exists a constant $C_N>0$ such that
$$\left|(\toe{f}\toe{g}u\mid v)_k-(\toe{fg}u\mid v)_k\right|
        \leq C_N k^{-N}\|u\|_k\|v\|_k.
$$
        
Note that
$$\left((\toe{f}\toe{g}-\toe{fg})u\mid v\right)_k
        =\left((\bg-I)g\,\bg u\,|\,\bar{f}\bg v\right)_k.
$$
Let $w_k=(\bg-I)g\,\bg u.$ Since $\bg$ is the orthogonal projection onto $H^0(M,L^k)$, $w_k$ is orthogonal to $H^0(M,L^k)$. And since $(1-\chi)g=0$, by Lemma \ref{off-diagonal}, for every $N\in\mathbb{N}$ there exists a constant $C_N>0$ such that
\begin{equation}\label{eq:offdiag-wk}
    \|(1-\chi)w_k\|_k =\|(1-\chi)\bg g\,\bg u\|_k
        \leq C_N k^{-N}\|u\|_k.
\end{equation}
Therefore,
\begin{equation}\label{eq:wklocalize}
        \|w_k-\chi w_k\|_k
        \leq C_N k^{-N}\|u\|_k
\end{equation}
for every $N\in\mathbb{N}$.
Let $s_k=\bar{f}\bg v$. Then $\bar{\partial}s_k=0$ on $U$. 
Now, we define
$$\alpha_k:=\bar\partial(\tilde\chi s_k)=
        (\bar\partial\tilde\chi)\bar{f}\bg v.$$
Therefore, $$\bar{\partial}\alpha_k=\bar{\partial}^2(\tilde{\chi}s_k)=0.$$
We see that$\supp\alpha_k\subset\supp\bar{\partial}\tilde\chi,$ and hence \begin{equation}\label{eq:suppchisuppalphaemptyintersection}
        \supp\chi\cap\supp\alpha_k=\emptyset.
\end{equation}

We now take $\gamma\in\cC^\infty(M)$ with $0\leq\gamma\leq1$ such that $\gamma=0$ on a neighborhood of $\supp\chi$ and $\gamma=1$ on a neighborhood of $\supp\bar\partial\tilde\chi$. We define a modified Hermitian metric
$$h^L_\epsilon=h^L e^{-2\epsilon\gamma},$$
where $\epsilon>0$ is sufficiently small so that the curvature of $h^L_\epsilon$ remains positive. On $L^k$, the corresponding modified Hermitian metric is
$$(h^L_\epsilon)^k
        =
        (h^L)^k e^{-2\epsilon k\gamma}.
$$

Since $\gamma=1$ on $\supp\alpha_k$, we have
$$\|\alpha_k\|_{k,\epsilon} =
    e^{-\epsilon k}\|\alpha_k\|_k.
$$
Since $\tilde\chi$ and $f$ are fixed and $\bg$ is an orthogonal projection, there exists a constant $C>0$ such that
\begin{equation}
    \|\alpha_k\|_k = \|(\bar\partial\tilde\chi)\bar{f}\bg v\|_k \leq C\|\bg v\|_k
        \leq C\|v\|_k.
\end{equation}
Hence
$$ \|\alpha_k\|_{k,\epsilon}\leq C e^{-\epsilon k}\|v\|_k.
$$
Since $e^{-\epsilon k}$ decays faster than any negative power of $k$, for every $N\in\mathbb{N}$ there exists a constant $C'_N>0$ such that
\begin{equation}\label{eq:alphakesitimate}
    \|\alpha_k\|_{k,\epsilon}\leq C'_N k^{-N}\|v\|_k.
\end{equation}
On the other hand, with the same fiber metric $(h^L_\epsilon)^k$, let $\|\,\cdot\,\|_{k,\omega,\epsilon}$ be the $L^2$ norm with respect to the volume form induced by $\omega.$ Since $M$ is compact, there exists a constant $C_\Theta>0$, independent of $k$, such that
$$C_\Theta^{-1}\|\eta\|_{k,\omega,\epsilon}
\leq\|\eta\|_{k,\epsilon}
\leq C_\Theta\|\eta\|_{k,\omega,\epsilon}
$$
for all $\eta\in\Omega^{0,q}(M,L^k)$, $q=0,1$.
Applying H\"ormander's $L^2$ estimate \cite{10.1007/BF02391775} in the form of \cite{DemaillyCADG}*{Chapter VIII,~Theorem 4.5}\footnote{Here we use the identification of $L^k$-valued $(0,q)$-forms with $L^k\otimes K_M^{-1}$-valued $(n,q)$-forms, for $q=0,1$, where $K_M^{-1}$ is equipped with the metric induced by $\omega$. Since $h_\epsilon^L$ is positive, the curvature of $L^k\otimes K_M^{-1}$ satisfies $ iR^{L^k\otimes K_M^{-1}}\geq ck\omega$ for some $c>0$ and all sufficiently large $k$.} with respect to $\omega$, we obtain that for all sufficiently large $k$ there exists $\beta_k$ such that
$$\bar\partial\beta_k=\alpha_k
$$
and a constant $C_H>0$ such that
\begin{equation*}
\|\beta_k\|_{k,\omega,\epsilon}\leq\frac{C_H}{\sqrt{k}}\|\alpha_k\|_{k,\omega,\epsilon}.
\end{equation*}
Hence, there exists $C'>0$ such that 
\begin{equation}
    \begin{split}
         \|\beta_k\|_{k,\epsilon}&\leq C_\Theta\|\beta_k\|_{k,\omega,\epsilon}\\
         &\leq \frac{C_\Theta C_H}{\sqrt{k}}\|\alpha_k\|_{k,\omega,\epsilon}\\
         &\leq\frac{C'}{\sqrt{k}}\|\alpha_k\|_{k,\epsilon}
    \end{split}
\end{equation}
It follows from \eqref{eq:alphakesitimate} that, for every $N\in\mathbb{N}$, there exists a constant $C''_N>0$ such that
$$ \|\beta_k\|_{k,\epsilon}\leq C''_N k^{-N}\|v\|_k.
$$
Since $\gamma=0$ on $\supp\chi$, we have
$$ \|\chi\beta_k\|_k=\|\chi\beta_k\|_{k,\epsilon}.
$$
Therefore, for every $N\in\mathbb{N}$, there exists a constant $B_N>0$ such that
\begin{equation}\label{eq:chibetakestimate}
        \|\chi\beta_k\|_k\leq B_N k^{-N}\|v\|_k.
\end{equation}
Now define
$$ \mathrm{b}_k:=\tilde\chi\bar{f}\bg v-\beta_k.
$$
Since $\bar\partial\beta_k=\bar\partial(\tilde\chi\bar{f}\bg v),$ we know that $\mathrm{b}_k$ is holomorphic. Since $\tilde\chi\equiv1$ on $\supp\chi$, we have
\begin{equation}
    \begin{split}
        \chi\beta_k
        &=
        \chi\tilde\chi\bar{f}\bg v-\chi\mathrm{b}_k\\
        &=
        \chi\left(\bar{f}\bg v-\mathrm{b}_k\right).
    \end{split}
\end{equation}
Hence, by \eqref{eq:chibetakestimate}, for every $N\in\mathbb{N}$ there exists a constant $B_N>0$ such that
\begin{equation}\label{eq:chifbgvminusbkestimate}
    \|\chi(\bar{f}\bg v-\mathrm{b}_k)\|_k\leq B_N k^{-N}\|v\|_k.
\end{equation}

Since $0\leq\gamma\leq1$, we have
$$ \|\beta_k\|_k\leq e^{\epsilon k}\|\beta_k\|_{k,\epsilon}.
$$
Using the H\"ormander estimate and $\|\alpha_k\|_{k,\epsilon} \leq C e^{-\epsilon k}\|v\|_k,$ we obtain
        $$\|\beta_k\|_k
        \leq
        C k^{-1/2}\|v\|_k.$$
Since $\bg$ is an orthogonal projection and $0\leq\tilde\chi\leq1$, we obtain
$$\begin{aligned}
    \|\mathrm{b}_k\|_k &\leq \|\tilde\chi\bar{f}\bg v\|_k+\|\beta_k\|_k\\
    &\leq \|f\|_\infty\|\bg v\|_k+Ck^{-1/2}\|v\|_k\\
    &\leq C'\|v\|_k
\end{aligned}
$$
for some constant $C'>0$ independent of $k$ and $v$.

We now return to
$$(w_k\,|\,\bar{f}\bg v)_k.
$$
By \eqref{eq:wklocalize}, for every $N\in\mathbb{N}$ there exists a constant $C_N>0$ such that
$$\left|(w_k\,|\,\bar{f}\bg v)_k-(\chi w_k\,|\,\bar{f}\bg v)_k\right|\leq C_N k^{-N}\|u\|_k\|v\|_k.
$$
Since $\|w_k\|_k\leq\|g\|_\infty\|u\|_k$, it follows from \eqref{eq:chifbgvminusbkestimate}, for every 
$$\left|(\chi w_k\,|\,\bar{f}\bg v)_k-
        (\chi w_k\,|\,\mathrm{b}_k)_k\right|
        \leq
        C_N k^{-N}\|u\|_k\|v\|_k.
$$
Moreover, 
$$(\chi w_k\,|\,\mathrm{b}_k)_k=
        (w_k\,|\,\mathrm{b}_k)_k-
        ((1-\chi)w_k\,|\,\mathrm{b}_k)_k.
$$
Since $w_k$ is orthogonal to $H^0(M,L^k)$ and $\mathrm{b}_k\in H^0(M,L^k)$, we have $(w_k\,|\,\mathrm{b}_k)_k=0.$ Furthermore, by \eqref{eq:offdiag-wk} and $\|\mathrm{b}_k\|_k\leq C\|v\|_k,$
for every $N\in\mathbb{N}$ there exists a constant $C_N>0$ such that
$$\left|((1-\chi)w_k\,|\,\mathrm{b}_k)_k\right|\leq C_N k^{-N}\|u\|_k\|v\|_k.
$$

Combining the above estimates, for every $N\in\mathbb{N}$ there exists a constant $C_N>0$ such that
$$\left|\left((\toe{f}\toe{g}-\toe{fg})u\mid v\right)_k\right|\leq C_N k^{-N}\|u\|_k\|v\|_k.
$$
Since $v$ is arbitrary, we have
$$ \|(\toe{f}\toe{g}-\toe{fg})u\|_k\leq C_N k^{-N}\|u\|_k
$$
for every $N\in\mathbb{N}$.

Thus,
$$\|\toe{f}\toe{g}-\toe{fg}\|\leq C_N k^{-N}
$$
for every $N\in\mathbb{N}$ with the $L^2$ operator norm.

By Theorem \ref{m.sch}, if $C_1(f,g)=C_2(f,g)=\dots=C_{r-1}(f,g)=0$, then $\|k^{-r}T_{C_r(f,g)}^{(k)}\|=O(k^{-r-1}),$ and hence
$\|T_{C_{r}(f,g)}^{(k)}\|=O(k^{-1}).$ By the norm estimate of the Toeplitz operators \cite{mamabtqkahler}*{(0.25)}, applied to the volume form $dv_\Theta$ as in \cite{mamabtqkahler}*{Remark 0.5} we have $$\lim_{k\to\infty}\|T^{(k)}_{C_r(f,g)}\|=\|C_{r}(f,g)\|_\infty.$$
See also \cite{BordemannMeinrenkenSchlichenmaier}*{Theorem~4.1} for the classical result. By induction, we obtain $C_r(f,g)=0$ for every $r\geq1$. Since $\rho\equiv1$ near $p$, the locality of $C_r$ implies that $C_r(f,g)(p)=C_r(f,\rho g_0)(p)=C_r(f, g_0)(p)=0$ for arbitrary $g_0$. Hence 
$$(f\ast_{BT}g)(p)=(fg)(p).$$
If $g$ is holomorphic near $p$, the same conclusion follows by applying the above argument to the adjoint Toeplitz operators.
\end{proof}
   
\begin{remark}\upshape\label{rmk:assumptionfg}
    Suppose $a$ is an anti-holomorphic function and $b$ is a holomorphic function on $U$. By the associativity of the star product and Lemma \ref{lemma:main gap}, for all smooth functions $f$ and $g$ we have
\begin{equation*}
    \begin{split}
        (af)\ast_{BT}g=(a\ast_{BT}f)\ast_{BT}g&=a\ast_{BT}(f\ast_{BT}g)=a(f\ast_{BT}g)\\
        f\ast_{BT}(gb)=f\ast_{BT}(g\ast_{BT}b)&=(f\ast_{BT}g)\ast_{BT}b=(f\ast_{BT}g)b
    \end{split}
\end{equation*}
Therefore, we get $$C_r(af,g)=aC_r(f,g),\quad C_r(f,gb)=bC_r(f,g)\qquad\text{for every}\ r\in\N_0.
$$
By choosing  $a=\ol{z_i}$ locally and comparing the coefficients of the bidifferential operators, we conclude that $C_r(\,\cdot\,,\,\cdot\,)$ has only holomorphic derivatives in the first argument. Similarly, by choosing $b=z_j$ we also obtain the vanishing of the holomorphic derivatives in the second argument with the same method. That is, $C_r(\,\cdot\,,\,\cdot\,)$ has only anti-holomorphic derivatives in the second argument. 
Consequently, $C_3(f,g)(p)$ depends only on the holomorphic derivatives of $f$ and the anti-holomorphic derivatives of $g$ at $p$. By Lemma~\ref{lemma:main gap} and bilinearity, we have $$C_3(f,g)(p) = C_3\big(f-f(p),g-g(p)\big)(p).$$ In the following computation we take $f$ holomorphic and $g$ anti-holomorphic near $p$, with $f(p)=g(p)=0$. We will return to arbitrary smooth functions at the end of the proof.
   
\end{remark}

Recall that the recurrence relation for $C_3$ is 
\begin{equation*}
b_{0,C_{3}(f,g)}=b_{3,f,g}-b_{3,fg}-b_{2,C_{1}(f,g)}-b_{1,C_{2}(f,g)}.
\end{equation*}
By Theorem \ref{thm:bjfrecurrence}, we have the following:
\begin{align}
b_{3,fg}(0)=&\frac{2}{b_0(0)}fg(0)(b_3(0)b_0(0)+b_2(0)b_1(0))\label{eq:van1}\\
+&\frac{1}{2b_0(0)}\Delta_0(\V fg(z)[b_0(0,z)b_2(z,0)+b_1(0,z)b_1(z,0)+b_2(0,z)b_0(z,0)])\label{eqn:rem1}\\
-&\frac{1}{4b_0(0)}\lap2(\phi_1\V fg(z)[b_0(0,z)b_2(z,0)+b_1(0,z)b_1(z,0)+b_2(0,z)b_0(z,0)])\label{eq:van2}\\
+&\frac{1}{8b_0(0)}\lap2(\V fg(z)[b_1(0,z)b_0(z,0)+b_0(0,z)b_1(z,0)])\label{eqn:rem2}\\
-&\frac{1}{24b_0(0)}\lap3(\phi_1\V fg(z)[b_1(0,z)b_0(z,0)+b_0(0,z)b_1(z,0)])\label{eqn:rem3}\\
+&\frac{1}{192b_0(0)}\lap4(\phi_1^2\V fg(z)[b_1(0,z)b_0(z,0)+b_0(0,z)b_1(z,0)])\label{eq:van3}\\
+&\frac{1}{48b_0(0)}\lap3(\V fg(z)b_0(0,z)b_0(z,0))\label{eqn:rem4}\\
-&\frac{1}{192b_0(0)}\lap4(\phi_1\V fg(z)b_0(0,z)b_0(z,0))\label{eqn:rem5}\\
+&\frac{1}{1920b_0(0)}\lap5(\phi_1^2\V fg(z)b_0(0,z)b_0(z,0))\label{eqn:rem6}\\
-&\frac{1}{34560b_0(0)}\lap6(\phi_1^3\V fg(z)b_0(0,z)b_0(z,0)).\label{eq:van4}
\end{align}

We first show that $b_{3,f,g}(0)=0$ under the assumption of Remark \ref{rmk:assumptionfg}. Since $f$ is holomorphic and $g$ is anti-holomorphic near $0$, it follows from \cite{chinyubtstar}*{(1.22)~and~(1.23)} that
$$b_{i,f}(z,z)=f(z)b_i(z,z),\quad b_{i,g}(z,z)=g(z)b_i(z,z),\quad\text{for}\ i=0,1\ \text{and}\ z\ \text{near}\ 0.$$ 

Following the arguments in \cite{chinyubtstar}*{Lemma 5.2}, we derive the functions $b_{i,f}(0,z)$ and $b_{i,g}(z,0)$ for $i=0,1$ and $z$ near $0$. Let $\xi$ be the variable on the diagonal, for every $\alpha\in\N^n_0$ we have
$$\partial^\alpha_{\overline{\xi}}(b_{i,f}(\xi,\xi))|_{\xi=0}=(\partial_{\overline{z}}+\partial_{\overline{w}})^\alpha b_{i,f}(z,w)|_{(z,w)=(0,0)}=\partial^\alpha_{\overline{w}}b_{i,f}(0,0),
$$
the second equality follows from \eqref{eqn:bjf}. Since $f$ is holomorphic near $0$, we have 
$$ \partial^\alpha_{\overline{w}}b_{i,f}(0,0)=f(0)\partial^\alpha_{\overline{w}}b_{i}(0,0).
$$
We have for every $\alpha\in\N^n_0$
$$\partial^\alpha_{\overline{w}}(b_{i,f}(0,w)-f(0)b_i(0,w))|_{w=0}=0.
$$
For every $\beta\in\mathbb N_0^n$ with $|\beta|\geq 1$,
\eqref{eq:biproperties} and \eqref{eqn:bjf} give
$$ \partial^\beta_w\partial^\alpha_{\overline{w}}(b_{i,f}(0,w)-f(0)b_i(0,w))|_{w=0}=0.
$$
Thus, for every $N\in\N$, we have
$$b_{i,f}(0,w)-f(0)b_i(0,w)=O(|w|^N).$$
Applying the similar argument on $b_{i,g}(z,0)$ we obtain that for $i=0,1$ and $z$ near $0$
$$b_{i,f}(0,z)=f(0)b_i(0,z)+O(|z|^\infty),\quad b_{i,g}(z,0)=g(0)b_i(z,0)+O(|z|^\infty).$$
Since $f(0)=g(0)=0$, both $b_{i,f}(0,z)$ and $b_{i,g}(z,0)$ vanish to infinite order at $0$ for $i=0,1$. In each summand of \eqref{eqn:bjfg} with $i=3$, we have $s+t\leq3$. Thus, either $s\leq1$ or $t\leq1$, and hence $b_{3,f,g}(0)=0$.

On the other hand, since $\phi_1(z)=O(|z|^4)$ we have $\phi_1^\mu(z)f(z)g(z)=O(|z|^{4\mu+2}).$ Since $\Delta_0^{2\mu}$ is a differential operator of order $4\mu$, the terms in \eqref{eq:van1}, \eqref{eq:van2}, \eqref{eq:van3}, and \eqref{eq:van4} vanish at $0$ for $\mu=0,1,2,3$, respectively. Thus, it remains to compute \eqref{eqn:rem1}, \eqref{eqn:rem2}, \eqref{eqn:rem3}, and \eqref{eqn:rem4}–\eqref{eqn:rem6}.
All expressions in the following computation are evaluated at \(z=0\). We omit the notation \((0)\) at the end of each term for clarity.

\begin{equation}
    (\ref{eqn:rem1})=\frac{1}{2\pi b_0(0)}\langle\partial{f},\partial{\bar{g}}\rangle_{\omega}(2b_{0}b_{2}+b_{1}^{2}).
\end{equation}

\begin{align}\label{eqn:rem22}
(\ref{eqn:rem2})=\frac{1}{8 b_0(0)}\Bigg\{ & \;\lap{2}(fg)\,2b_{1} b_0(0)   \\[6pt]
&+ 2\sum_{j=1}^n \frac{1}{\lambda_{j}}
   \Bigg(
     \frac{\partial}{\partial \zj}\lap{}(fg)\,
     \frac{\partial}{\partial \bzj}
       \Big(\V \big(b_{1}(0,z)b_{0}(z,0)+b_{0}(0,z)b_{1}(z,0)\big)\Big) \notag \\
&\qquad\qquad
   + \frac{\partial}{\partial \bzj}\lap{}(fg)\,
     \frac{\partial}{\partial \zj}
       \Big(\V \big(b_{1}(0,z)b_{0}(z,0)+b_{0}(0,z)b_{1}(z,0)\big)\Big)
   \Bigg) \notag \\[6pt]
&+ 2 \lap{}(fg)\,
     \lap{}\Big(\V \big(b_{1}(0,z)b_{0}(z,0)+b_{0}(0,z)b_{1}(z,0)\big)\Big) \notag \\[6pt]
&+ 2\sum_{i,j=1}^n \frac{1}{\lambda_{j}\lambda_{i}}\,
     \frac{\partial^{2}(fg)}{\partial \zi \partial \bzj}\,
     \frac{\partial^{2}}{\partial \bzi \partial \zj}
       \Big(\V \big(b_{1}(0,z)b_{0}(z,0)+b_{0}(0,z)b_{1}(z,0)\big)\Big)
\Bigg\}.\notag
\end{align}

\begin{equation}
\begin{split}
    (\ref{eqn:rem3})=\frac{- b_0(0)}{24}&\Bigg\{
    (\frac{3}{2\pi^{2}}\hat{r}-\frac{3}{4\pi^{2}}r)(\lap{2}\phi)(0)\langle\partial f,\partial\bar{g}\rangle_{\omega}\\&\qquad\qquad\qquad\qquad\qquad\quad\quad\quad\quad-\frac{3}{2\pi^{3}}(2\hat{r}-r)\langle Ric_{\omega},\bar{\partial}\bar{f}\wedge\partial \bar{g}\rangle_{\omega}
    \Bigg\}.
\end{split}
\end{equation}

\begin{align}\label{eq:rem44}
(\ref{eqn:rem4})=\frac{1}{48 b_0(0)}&\Bigg\{\;\lap{3}(fg) b_0(0)^2  \\[6pt]
&\,+ 3\Big(
    \lap{2}(fg)\,\lap{}\widetilde{\V}
    + \lap{}(fg)\,\lap{2}\widetilde{\V} \notag \\
&\qquad\qquad\qquad
    + 2\sum_{i,j=1}^n \frac{1}{\lambda_{i}\lambda_{j}}\,
      \frac{\partial^{2}}{\partial \zi \partial \bzj}\lap{}(fg)\,
      \frac{\partial^{2}}{\partial \bzi \partial \zj}\widetilde{\V}
  \Big) \notag \\[6pt]
&\,+ 6\sum_{i,j=1}^n \frac{1}{\lambda_{i}\lambda_{j}}\,
    \frac{\partial^{2}(fg)}{\partial \zi \partial \bzj}\,
    \frac{\partial^{2}}{\partial \bzi \partial \zj}\Delta_0\widetilde{\V} \notag \\[6pt]
&\,+ 6\sum_{i=1}^n \frac{1}{\lambda_{i}}\Bigg(
      \frac{\partial}{\partial \zi}\lap{}(fg)\,
      \frac{\partial}{\partial \bzi}\lap{}\widetilde{\V}
      + \frac{\partial}{\partial \bzi}\lap{}(fg)\,
      \frac{\partial}{\partial \zi}\lap{}\widetilde{\V}
  \Bigg) \notag \\[6pt]
&\,+ 3\sum_{i,j,k=1}^n \frac{1}{\lambda_{i}\lambda_{j}\lambda_{k}}\Bigg(
      \frac{\partial^{3}(fg)}{\partial \zi \partial \zj \partial \bzk}\,
      \frac{\partial^{3}}{\partial \bzi \partial \bzj \partial \zk}\widetilde{\V}\notag
      \\
      &\,\qquad\qquad\qquad\qquad\qquad\qquad+ \frac{\partial^{3}(fg)}{\partial \bzi \partial \bzj \partial \zk}\,
      \frac{\partial^{3}}{\partial \zi \partial \zj \partial \bzk}\widetilde{\V}
  \Bigg)
\Bigg\}.\notag
\end{align}

\begin{equation}\label{eq:rem55}
\begin{aligned}
(\ref{eqn:rem5})=\frac{-1}{192 b_0(0)}\Biggl\{&
\; 6 \lap{2}\phi_{1}\,\lap{2}(fg\widetilde{\V}) \\[6pt]
&+ 6\sum_{i,j,k,l=1}^n \frac{1}{\lambda_{i}\lambda_{j}\lambda_{k}\lambda_{l}}\,
   \frac{\partial^{4}\phi_{1}}{\partial \zi \partial \bzj \partial \zk \partial \bzl}\,
   \frac{\partial^{4}}{\partial \bzi \partial \zj \partial \bzk \partial \zl}(fg\widetilde{\V}) \\[6pt]
&+ 24\sum_{i,j=1}^n \frac{1}{\lambda_{i}\lambda_{j}}\,
   \frac{\partial^{2}}{\partial \zi \partial \bzj}\lap{}\phi_{1}\,
   \frac{\partial^{2}}{\partial \bzi \partial \zj}\lap{}(fg\widetilde{\V}) \\[6pt]
&+ 4 \lap{3}\phi_{1}\,\lap{}(fg)  b_0(0)^2
  + 12 b_0(0)^2\sum_{i,j=1}^n \frac{1}{\lambda_{i}\lambda_{j}}\,
   \frac{\partial^{2}}{\partial \zi \partial \bzj}\lap{2}\phi_{1}\,
   \frac{\partial^{2}(fg)}{\partial \bzi \partial \zj} \\[6pt]
&+ 12\sum_{i=1}^n \frac{1}{\lambda_{i}}\Bigl(
     \frac{\partial}{\partial \zi}\lap{2}\phi_{1}\,
     \frac{\partial}{\partial \bzi}\lap{}(fg\widetilde{\V})
   + \frac{\partial}{\partial \bzi}\lap{2}\phi_{1}\,
     \frac{\partial}{\partial \zi}\lap{}(fg\widetilde{\V})
   \Bigr) \\[6pt]
&+ 12\sum_{i,j,k=1}^n \frac{1}{\lambda_{i}\lambda_{j}\lambda_{k}}\Bigl(
     \frac{\partial^{3}}{\partial \zi \partial \zj \partial \bzk}\lap{}\phi_{1}\,
     \frac{\partial^{3}}{\partial \bzi \partial \bzj \partial \zk}(fg\widetilde{\V}) \\
&\qquad\qquad\qquad\qquad
   + \frac{\partial^{3}}{\partial \bzi \partial \bzj \partial \zk}\lap{}\phi_{1}\,
     \frac{\partial^{3}}{\partial \zi \partial \zj \partial \bzk}(fg\widetilde{\V})
   \Bigr)
\Biggr\}.
\end{aligned}
\end{equation}

\begin{equation}
\begin{aligned}
(\ref{eqn:rem6})=\frac{ b_0(0)}{1920}\Bigg\{&
 \frac{5}{\pi}(\lap{4}\phi_{1}^{2})\innerproduct{\partial f}{\partial\bar{g}}
 -\frac{120}{\pi^{2}}\lap{2}\phi_{1}\innerproduct{Ric_\omega}{\bar\partial\bar{f}\wedge\partial\bar{g}}\\[6pt]
& -\frac{240}{\pi^{3}}\innerproduct{R\circ Ric_\omega}{\bar\partial\bar{f}\wedge\partial\bar{g}}
 +\frac{240}{\pi^3}\innerproduct{Ric_\omega^2}{\bar\partial\bar{f}\wedge\partial\bar{g}}+\frac{120}{\pi^{3}}
 \innerproduct{R^2}{\bar\partial\bar{f}\wedge\partial\bar{g}}
\Bigg\},
\end{aligned}
\end{equation}
where $\widetilde{\V}(z)=\V(z)b_{0}(0,z)b_{0}(z,0)$. By explicitly computing the differential operator $\Delta_0$ and taking the holomorphic derivative of $f$ and the anti-holomorphic derivative of $g$ into account, and using Lemmas \ref{lemma:localcomputeofglobalfunction} and \ref{lemma:localcomputeforcoefficients} together with \cite{chinyubtstar}*{Theorem 2.2, Corollary 2.3}, \eqref{eq:rsquare} and \eqref{eq:rricrrdetlocal}, we obtain:

\begin{equation}\label{eq:pm1}
(\ref{eqn:rem1})=\frac{1}{2b_0(0)\pi}\innerproduct{\partial f}{\partial\overline{g}}(2b_0b_2+b_1^2).
\end{equation}

\begin{equation}\label{eq:pm2}
\begin{aligned}
(\ref{eqn:rem2})=\frac{ b_0(0)}{8}\Bigg\{ &
 \left(\frac{\hat{r}}{2\pi}-\frac{r}{4\pi}\right)\lap2(fg)
 + \frac{1}{\pi}\,\innerproduct{\partial f}{\partial \overline{g}}
   \left(-\frac{\hat{r}^{2}}{2\pi^{2}}+\frac{r\hat{r}}{4\pi^{2}}\right) \\[6pt]
& -\left(\frac{\hat{r}}{\pi^{3}}-\frac{r}{2\pi^{3}}\right)
   \innerproduct{\Rdeter}{\bar\partial\bar{f}\wedge\partial\bar{g}} \\[6pt]
& + \frac{1}{4\pi^{3}}\sum_{k=1}^n\Big(
   \innerproduct{D^{1,0}\partial f(e_k)\otimes \overline{\partial}g(\overline{e_k})}{\partial(2\bar{\hat{r}}-\bar{r})} \\
&\qquad\qquad\;\;
 +\innerproduct{\partial f(e_k)\otimes D^{0,1}\overline{\partial}g(\overline{e_k})}{\overline{\partial}(2\bar{\hat{r}}-\bar{r})}
   \Big)
\Bigg\}.
\end{aligned}
\end{equation}

\begin{equation}\label{eq:pm3}
(\ref{eqn:rem3})=\frac{- b_0(0)}{24}\Bigg\{
 \frac{6}{\pi}\lap2\phi\left(\frac{\hat{r}}{4\pi}-\frac{r}{8\pi}\right)\innerproduct{\partial f}{\partial \overline{g}}
 - \frac{3}{2\pi^{3}}(2\hat{r}-r)\innerproduct{Ric_{\omega}}{\bar\partial\bar{f}\wedge\partial\bar{g}}
\Bigg\}.
\end{equation}

\begin{equation}\label{eq:pm4}
\begin{aligned}
(\ref{eqn:rem4})=\frac{ b_0(0)}{48}\Bigg\{&
 \lap3(fg) \\[6pt]
&+ 3\Big(
   -\frac{\hat{r}}{2\pi}\lap2(fg)
   \\&\quad+ \frac{1}{\pi}\innerproduct{\partial f}{\partial \bar{g}}
     \Big(
       \frac{\Delta_{\omega}\hat{r}}{4\pi^2}
       + \frac{1}{\pi^2}\innerproduct{\Rdeter}{Ric_{\omega}}
       + \frac{\hat{r}^2}{4\pi^2}
       + \frac{1}{\pi^2}|\Rdeter|^2_{\omega}
     \Big) \\
&\quad
   - \frac{2}{\pi^3}\sum_{j=1}^n\innerproduct{\Rdeter}{D^{0,1}\bar\partial\bar{f}(\overline{e_j})\wedge D^{1,0}\partial\bar{g}(e_j) }
   \Big) \\[6pt]
&+ 6\Big(
   - \frac{1}{2\pi^3}\big(\innerproduct{\bar{\partial}\partial\hat{r}}{\bar\partial\bar{f}\wedge\partial\bar{g}}
   - \innerproduct{\bar{\partial}\partial\hat{k}}{\bar\partial\bar{f}\wedge\partial\bar{g}}\big) \\
&\qquad
   + \frac{\hat{r}}{2\pi^3}\innerproduct{\Rdeter}{\bar\partial\bar{f}\wedge\partial\bar{g}}
   + \frac{1}{\pi^3}\innerproduct{(\Rdeter)^2}{\bar\partial\bar{f}\wedge\partial\bar{g}}
   \Big) \\[6pt]
&- \frac{3}{\pi^3}\sum_{j=1}^n\Big(
   \innerproduct{\partial\hat{r}}{D^{1,0}\partial\bar{g}(e_j)\otimes\pb\bar{f}(\overline{e_j})}
   + \innerproduct{\pb\hat{r}}{D^{0,1}\pb \bar{f}(\overline{e_j})\otimes\partial\bar{g}(e_j)}
   \Big) \\[6pt]
&- \frac{3}{\pi^3}\Big(
   \innerproduct{D^{0,1}\Rdeter}{D^{0,1}\pb\bar{f}\otimes\partial\bar{g}}
   + \innerproduct{D^{0,1}\pb g\otimes\partial f}{D^{0,1}\Rdeter}
   \Big)
\Bigg\},
\end{aligned}
\end{equation}
where
\begin{equation}\label{eq:khatdef}
\begin{split}
    \hat{k}(z)
    :&=\hat{r}(z)+2\pi\Delta_0\log \V(z) \\
&= \hat{r}(z)
   + 2\pi\Bigg(
      \sum_{j=1}^n\frac{1}{\lambda_j}
      \Big(
        -\frac{1}{\V^2}\left|\frac{\partial V_\Theta}{\partial z_j}\right|^2
        + \frac{1}{\V}\frac{\partial^2 V_\Theta}{\partial \overline{z_j}\,\partial z_j}
      \Big)
    \Bigg)(z),
\end{split}
\end{equation}
and the following identities are applied in the fifth and sixth lines of \eqref{eq:pm4}: 
\begin{equation}
    \frac{\partial^2\widetilde{\V}}{\pzj\pbzi}(z)=\widetilde{\V}\frac{\partial^2\log\widetilde{\V}}{\pbzi\pzj}(z)+\widetilde{\V}\frac{\partial\log\widetilde{\V}}{\pzj}\frac{\partial\log\widetilde{\V}}{\pbzi}(z)
\end{equation}
and
\begin{equation}\label{eq:ijkkvtheta}
    \frac{\partial^2}{\pbzi\pzj}\lap{}\widetilde{\V}(0)= b_0(0)^2\Bigg(\frac{\partial^2}{\pbzi\pzj}\lap{}\log\V+\frac{\partial^2\log\V}{\pbzi\pzj}\lap{}\log\V+\sum_{t=1}^n\frac{1}{\lambda_t}\frac{\partial^2\log\V}{\pbzi\pzt}\frac{\partial^2\log\V}{\pbzt\pzj}\Bigg)(0).
\end{equation}

\begin{equation}\label{eq:pm5}
\begin{aligned}
(\ref{eqn:rem5})=\\\frac{- b_0(0)}{192}\Bigg\{&
6\lap2\phi_1\Big(
   -\frac{\hat{r}}{\pi^2}\innerproduct{\partial f}{\partial\bar{g}}
   -\frac{2}{\pi^2}\innerproduct{\Rdeter}{\bar\partial\bar{f}\wedge\partial\bar{g}}
   + \lap2(fg)
\Big) \\[6pt]
&+ \frac{6}{\pi^3}\Big(
   -4\innerproduct{R\circ\Rdeter}{\bar\partial\bar{f}\wedge\partial\bar{g}}
   + \innerproduct{R}{D^{0,1}\bar\partial\bar{f}\,\widetilde{\otimes}\,D^{1,0}\partial\bar{g}}
\Big) \\[6pt]
&+ \frac{24}{\pi^3}\Big(
   \frac{\hat{r}}{2}\innerproduct{Ric_{\omega}}{\bar\partial\bar{f}\wedge\partial\bar{g}}
   + \innerproduct{Ric_{\omega}}{\Rdeter}\innerproduct{\partial f}{\partial\bar{g}} \\
&\qquad
   + \innerproduct{Ric_\omega\circ\Rdeter+\Rdeter\circ Ric_\omega}{\bar\partial\bar{f}\wedge\partial\bar{g}}
   \\&\qquad\qquad\qquad\qquad\quad- \sum_{j=1}^n\innerproduct{Ric_{\omega}}{D^{0,1}\bar\partial\bar{f}(\overline{e_j})\wedge D^{1,0}\partial\bar{g}(e_j) }
\Big) \\[6pt]
&+ \frac{4}{\pi}\lap3\phi_1\innerproduct{\partial f}{\partial\bar{g}} \\[6pt]
&+ 12\Big(-
   \frac{1}{2\pi^3}\big(\innerproduct{\pb\partial r}{\bar\partial\bar{f}\wedge\partial\bar{g}}
   - \innerproduct{\pb\partial k}{\bar\partial\bar{f}\wedge\partial\bar{g}}\big)
   %\\&\qquad\qquad\qquad\qquad\qquad\qquad\quad\quad- \frac{3}{\pi^3}\innerproduct{R\circ Ric_{\omega}}{\partial\bar{g}\wedge\bar\partial\bar{f}}
\Big) 
\\[6pt]
&+ 12\Big(
   -\frac{1}{2\pi^3}\sum_{j=1}^n\Big(
      \innerproduct{\partial r}{D^{1,0}\partial\bar{g}(e_j)\otimes\bar{\partial}\bar{f}(\overline{e_j})}
      \\&\qquad\qquad\qquad\qquad\qquad\qquad\quad+ \innerproduct{\bar{\partial}r}{\partial\bar{g}(e_j)\otimes D^{0,1}\bar{\partial}\bar{f}(\overline{e_j})}
   \Big) \\
&\qquad
   - \frac{1}{\pi^3}\Big(
      \innerproduct{D^{0,1}Ric_{\omega}}{D^{0,1}\bar{\partial}\bar{f}\otimes\partial\bar{g}}
      \\&\qquad\qquad\qquad\qquad\qquad\qquad+ \innerproduct{D^{0,1}\bar{\partial}g\otimes\partial f}{D^{0,1}Ric_{\omega}}
   \Big)
\Big)
\Bigg\}.
\end{aligned}
\end{equation}
where
\begin{equation}\label{eq:defofk}
k(z):=r(z)+2\pi\Delta_0^2\phi_1(z).
\end{equation}

\begin{equation}\label{eq:pm6}
\begin{aligned}
(\ref{eqn:rem6})=\frac{ b_0(0)}{1920}\Bigg\{&
 \frac{5}{\pi}(\lap4\phi_{1}^2)\innerproduct{\partial f}{\partial\bar{g}} \\[6pt]
&+ 20\Big(
   -\frac{6}{\pi^2}(\lap2\phi_1)\innerproduct{Ric_\omega}{\bar\partial\bar{f}\wedge\partial\bar{g}}
   -\frac{12}{\pi^3}\innerproduct{R\circ Ric_\omega}{\bar\partial\bar{f}\wedge\partial\bar{g}} \\
&\qquad
   +\frac{12}{\pi^3}\innerproduct{Ric_\omega^2}{\bar\partial\bar{f}\wedge\partial\bar{g}}
   +\frac{6}{\pi^3}\innerproduct{R^2}{\bar\partial\bar{f}\wedge\partial\bar{g}}
   \Big)
\Bigg\}.
\end{aligned}
\end{equation}
\newpage
We now compute $b_{1,C_2(f,g)}(0)$ and $b_{2,C_1(f,g)}(0)$ under the assumptions in Remark \ref{rmk:assumptionfg}. In the following computation, we use the fact that $\bar\partial f=\partial g=0$ near $0$. We call a derivative of positive order \emph{pure} if it contains only the operators $\frac{\partial}{\partial z_i}$ or only the operators $\frac{\partial}{\partial \ol z_i}$.
We call it \emph{mixed} if it involves both types. For example, $\frac{\partial^2}{\partial z_i\partial z_j}$ is pure even when $i\ne j$, while $\frac{\partial^2}{\partial z_i\partial \ol z_i}$ is mixed.
Thus, all mixed partial derivatives of $f$ and $g$ vanish.  However, the mixed derivatives of $C_1(f,g)$ and $C_2(f,g)$ may still contribute, since the derivatives may act on the coefficients of the metric, connections and curvatures.

We first consider \(b_{1,C_2(f,g)}(0)\).
Recall that 
\begin{equation}\label{eq:proofforb1c21}
    C_2(f,g)=\frac{1}{8\pi^2}\innerproduct{D^{1,0}\partial f}{D^{1,0}\partial\overline
        g}+\frac{1}{4\pi^2}\innerproduct{\overline{\partial}g\wedge\partial f}{\Rdeter},
\end{equation}
and from \cite{chinyubtstar}*{Theorem~1.4} we have
\begin{equation}\label{eq:proofforb1c22}
    b_{1,h}(z)=(2\pi)^{-n}\det\dot{R}^L(z)h(z)\big(\frac{1}{4\pi}\hat{r}-\frac{1}{8\pi}r\big)(z)-(2\pi)^{-n}\det\dot{R}^L(z)\big(\frac{1}{4\pi}\Delta_\omega h\big)(z),
\end{equation}
for any smooth function $h$ on $M.$
By choosing $h=C_2(f,g)$, from \eqref{eq:proofforb1c21} and \eqref{eq:proofforb1c22} we have
\begin{equation}\label{eq:b1c2first}
    \begin{split}
        b_{1,C_2(f,g)}(0)&= b_0(0)\cdot\Bigg(C_2(f,g)\Big(\frac{\hat{r}}{4\pi}-\frac{r}{8\pi}\Big)-\frac{1}{4\pi}\Delta_\omega C_2(f,g)\Bigg)(0)\\
        &= b_0(0)\cdot\Bigg(\frac{1}{8\pi^2}\Big(\frac{\hat{r}}{4\pi}-\frac{r}{8\pi}\Big)\innerproduct{D^{1,0}\partial f}{D^{1,0}\partial\bar{g}}+\frac{1}{4\pi^2}\Big(\frac{\hat{r}}{4\pi}-\frac{r}{8\pi}\Big)\innerproduct{\bar\partial g\wedge\partial f}{\Rdeter}\\
        &\,\,\,\,+\frac{1}{2}\Delta_0\Big(\frac{1}{8\pi^2}\innerproduct{D^{1,0}\partial f}{D^{1,0}\partial \bar{g}}+\frac{1}{4\pi^2}\innerproduct{\bar\partial g\wedge\partial f}{\Rdeter}\Big)\Bigg)(0).
    \end{split}
\end{equation}
All expressions below are evaluated at $z=0$. We omit $(0)$ for clarity.
From Lemma \ref{lemma:hijdeltaomega}, by direct computation, we have
\begin{equation}\label{eq:b1c2eq1}
    \begin{split}
        \Delta_0\innerproduct{D^{1,0}\partial f}{D^{1,0}\partial\bar{g}}&=\pi^2\Delta_0^3(fg)+\frac{1}{\pi}\innerproduct{R^2}{\bar\partial\bar{f}\wedge\partial\bar{g}}-\frac{2}{\pi}\innerproduct{R}{D^{0,1}\bar{\partial}\bar{f}\,\widetilde{\otimes}\,D^{1,0}\partial\bar{g}}\\&+\frac{1}{\pi}\innerproduct{D^{0,1}Ric_\omega}{D^{0,1}\bar{\partial}\bar{f}\otimes\partial\bar{g}}+\frac{1}{\pi}\innerproduct{D^{0,1}\bar{\partial}g\otimes\partial f}{D^{0,1}Ric_\omega}\\&+\frac{2}{\pi}\sum_{j=1}^n\innerproduct{D^{0,1}\bar{\parital}g(\overline{e_j})\wedge D^{1,0}\partial f(e_j)}{Ric_\omega}
    \end{split}
\end{equation}
and 
\begin{equation}\label{eq:b1c2eq2}
    \begin{split}
        \Delta_0&\innerproduct{\bar{\partial}g\wedge\partial f}{\Rdeter}\\=-\Delta_0&\Big(\sum_{i,j=1}^n\frac{\pi^2}{\lambda_i\lambda_j}\frac{\partial f}{\pzi}\frac{\partial g}{\pbzj}\frac{\partial^2\log V_\Theta}{\pbzi\pzj}\Big)+\Delta_0\Big(\sum_{i,j,k=1}^n\frac{\pi^2}{\lambda_i\lambda_j\lambda_k}\frac{\partial f}{\pzi}\frac{\partial g}{\pbzj}\frac{\partial^2\phi_1}{\pzk\pbzi}\frac{\partial^2\log V_\Theta}{\pbzk\pzj}\Big)\\+\Delta_0&\Big(\sum_{i,j,k=1}^n\frac{\pi^2}{\lambda_i\lambda_j\lambda_k}\frac{\partial f}{\pzi}\frac{\partial g}{\pbzj}\frac{\partial^2\phi_1}{\pzj\pbzk}\frac{\partial^2\log V_\Theta}{\pbzi\pzk}\Big)\\
        =\frac{1}{\pi}\sum_{k=1}^n&\innerproduct{ D^{0,1}\bar{\partial}g(\overline{e_k})\wedge D^{1,0}\partial f(e_k)}{\Rdeter}+\frac{1}{\pi}\innerproduct{Ric_\omega\circ\Rdeter+\Rdeter\circ Ric_\omega}{\bar\partial\bar{f}\wedge\partial\bar{g}}\\
        +\frac{1}{\pi}&\Big(\innerproduct{D^{0,1}\Rdeter}{D^{0,1}\bar{\parital}\bar{f}\otimes\partial \bar{g}}+\innerproduct{D^{0,1}\bar{\partial}g\otimes\partial f}{D^{0,1}\Rdeter}\Big)\\
        -\Big(\frac{-1}{2\pi}&\big(\innerproduct{\bar{\partial}\partial\hat{r}}{\bar\partial\bar{f}\wedge\partial\bar{g}}-\innerproduct{\bar{\partial}\partial\hat{k}}{\bar\partial\bar{f}\wedge\partial\bar{g}}\big)\Big).
    \end{split}
\end{equation}
\newpage
From \eqref{eq:b1c2first}, \eqref{eq:b1c2eq1} and \eqref{eq:b1c2eq2}, we obtain
\begin{lemma}
Under the assumptions of Remark \ref{rmk:assumptionfg}, at $z=0$ we have
\begin{equation}\label{eq:pm7b1c2}
\begin{aligned}b_{1,C_2(f,g)}= b_0(0)\cdot\Bigg(
&\frac{1}{8\pi^2}\left(\frac{\hat{r}}{4\pi}-\frac{r}{8\pi}\right)
   \innerproduct{D^{1,0}\partial f}{D^{1,0}\partial\bar{g}} \\[6pt]
&+ \frac{1}{4\pi^2}\left(\frac{\hat{r}}{4\pi}-\frac{r}{8\pi}\right)
   \innerproduct{\bar{\partial}g\wedge\partial f}{\Rdeter} \\[6pt]
&+ \frac{1}{16}\Bigg\{
      \lap3(fg)
      + \frac{1}{\pi^3}\innerproduct{R^2}{\bar\partial\bar{f}\wedge\partial\bar{g}}
      - \frac{2}{\pi^3}\innerproduct{R}{D^{0,1}\bar\partial \bar{f}\,\widetilde{\otimes}\,D^{1,0}\partial\bar{g}} \\
&\qquad\qquad
      + \frac{2}{\pi^3}\sum_{j=1}^n\innerproduct{D^{0,1}\bar{\partial}g(\overline{e_j})\wedge D^{1,0}\partial f(e_j)}{Ric_\omega}
   \Bigg\} \\[6pt]
&+ \frac{1}{16\pi^3}\Bigg\{
      \innerproduct{D^{0,1}Ric_\omega}{D^{0,1}\bar{\partial}\bar{f}\otimes\partial\bar{g}}
      + \innerproduct{D^{0,1}\bar{\partial}g\otimes\partial f}{D^{0,1}Ric_\omega}
   \Bigg\} \\[6pt]
&+ \frac{1}{8}\Bigg\{
      \frac{1}{\pi^3}\sum_{k=1}^n\innerproduct{D^{0,1}\bar{\partial}g(\overline{e_k})\wedge D^{1,0}\partial f(e_k)}{\Rdeter}
      \\&\qquad\qquad+ \frac{1}{\pi^3}\innerproduct{Ric_\omega\circ\Rdeter+\Rdeter\circ Ric_\omega}{\bar\partial\bar{f}\wedge\partial\bar{g}} \\
&\qquad\qquad
      + \frac{1}{\pi^3}\Big(
          \innerproduct{D^{0,1}\Rdeter}{D^{0,1}\bar\partial\bar{f}\otimes\partial\bar{g}}
          + \innerproduct{D^{0,1}\bar{\partial}g\otimes\partial f}{D^{0,1}\Rdeter}
        \Big) \\
&\qquad\qquad
      + \frac{1}{2\pi^3}\innerproduct{\bar{\partial}\partial(\hat{r}-\hat{k})}{\bar\partial\bar{f}\wedge\partial\bar{g}}
   \Bigg\}\Bigg).
\end{aligned}
\end{equation}
\end{lemma}

Now, we show the computation of $b_{2,C_1(f,g)}(0):$\\
Recall that 
\begin{equation}\label{eq:c1fg}
C_1(f,g)=\frac{-1}{2\pi}\innerproduct{\partial f}{\partial\bar{g}},    
\end{equation} 
and from \cite{chinyubtstar}*{Theorem~1.4} we have
\begin{align}\label{eq:b2formula}
    b_{2,h}(z)=&(2\pi)^{-n}\det\dot{R}^L(z)h(z)\Big(\frac{r^2}{128\pi^2}
   - \frac{r\hat{r}}{32\pi^2}
   + \frac{\hat{r}^2}{32\pi^2}
   - \frac{\Delta_\omega\hat{r}}{32\pi^2}
   - \frac{|\Rdeter|^{2}_\omega}{8\pi^2} \\
   &+ \frac{\innerproduct{Ric_\omega}{\Rdeter}}{8\pi^2}
   + \frac{\Delta_\omega r}{96\pi^2}
   - \frac{|Ric_\omega|^2_\omega}{24\pi^2}
   + \frac{|R^{TM}_{\omega}|^{2}_\omega}{96\pi^2}\Big)\notag\\
   &+(2\pi)^{-n}\det\dot{R}^L(z)\Big(\frac{1}{16\pi^2}(\Delta_\omega h)(-\hat{r}+\frac{1}{2}r)
   -\frac{1}{4\pi^2}\innerproduct{\bar{\partial}\partial h}{\Rdeter}\notag\\
   &+\frac{1}{8\pi^2}\innerproduct{\bar{\partial}\partial h}{Ric_\omega}
   +\frac{1}{32\pi^2}\Delta_\omega^2 h\Big)\notag
\end{align}
for any smooth function $h$ on $M.$ By choosing $h=C_1(f,g)$, from Lemma \ref{lemma:hijdeltaomega} and direct computation we obtain the following equations. All expressions below are evaluated at $z=0$. We omit $(0)$ for clarity.
\begin{align}
    \Delta_\omega C_1(f,g)&=\frac{1}{\pi}\innerproduct{D^{1,0}\partial f}{D^{1,0}\partial\bar{g}}+\frac{1}{\pi}\innerproduct{Ric_\omega}{\bar\partial\bar{f}\wedge\partial\bar{g}},\label{eq:b2c11}\\
    %%%%%%%%
    \frac{-1}{4\pi^2}\innerproduct{\bar{\partial}\partial C_1(f,g)}{\Rdeter}&=\frac{1}{8\pi^3}\Big(\sum_{j=1}^n\innerproduct{D^{0,1}\bar{\partial}g(\overline{e_j})\wedge D^{1,0}\partial f(e_j)}{\Rdeter}-\innerproduct{R\circ\Rdeter}{\bar\partial\bar{f}\wedge\partial\bar{g}}\Big)\label{eq:b2c12}\\
    %%%%%%%%
    \frac{1}{8\pi^2}\innerproduct{\bar{\partial}\partial C_1(f,g)}{Ric_\omega}&=\frac{-1}{16\pi^3}\Big(\sum_{j=1}^n\innerproduct{D^{0,1}\bar{\partial}g(\overline{e_j})\wedge D^{1,0}\partial f(e_j)}{Ric_\omega}-\innerproduct{R\circ Ric_\omega}{\bar\partial\bar{f}\wedge\partial\bar{g}}\Big)\label{eq:b2c13}\\
    %%%%%%%%
    \frac{1}{32\pi^2}\Delta_\omega^2 C_1(f,g)=\frac{-1}{16}&\Big(\lap{3}(fg)+\frac{3}{\pi^3}\sum_{j=1}^n\innerproduct{Ric_\omega}{D^{0,1}\bar{\partial}\bar{f}(\overline{e_j})\wedge D^{1,0}\partial\bar{g}(e_j)}\label{eq:b2c14}\\
    &\,-\frac{2}{\pi^3}\innerproduct{R}{D^{0,1}\bar{\partial}\bar{f}\,\widetilde{\otimes}\,D^{1,0}\partial\bar{g}}
    +\frac{1}{2\pi^3}\innerproduct{\bar{\partial}\partial (r-k)}{\bar\partial\bar{f}\wedge\partial\bar{g}}\notag\\
    &\,-\frac{1}{\pi^3}\innerproduct{R\circ Ric_\omega}{\bar\partial\bar{f}\wedge\partial\bar{g}}
    +\frac{2}{\pi^3}\innerproduct{R^2}{\bar\partial\bar{f}\wedge\partial\bar{g}}\notag
    +\frac{2}{\pi^3}\innerproduct{Ric_\omega^2}{\bar\partial\bar{f}\wedge\partial\bar{g}}\notag\\
    &\,+\frac{2}{\pi^3}\big(\innerproduct{D^{0,1}Ric_\omega}{D^{0,1}\bar{\partial}\bar{f}\otimes\partial\bar{g}}+\innerproduct{D^{0,1}\bar{\partial}g\otimes\partial f}{D^{0,1}Ric_\omega}\big)\Big)\notag
\end{align}
From \eqref{eq:b2c11}, \eqref{eq:b2c12}, \eqref{eq:b2c13} and \eqref{eq:b2c14} we obtain 
\begin{lemma} Under the assumptions of Remark \ref{rmk:assumptionfg}, at $z=0$ we have
    \begin{equation}\label{eq:pm8b2c1}%proofed
\begin{aligned}
b_{2,C_1(f,g)}=&-\frac{ b_0}{2\pi}\Bigg\{
   \frac{r^2}{128\pi^2}
   - \frac{r\hat{r}}{32\pi^2}
   + \frac{\hat{r}^2}{32\pi^2}
   - \frac{\Delta_\omega\hat{r}}{32\pi^2}
   - \frac{|\Rdeter|^{2}_\omega}{8\pi^2} \\[3pt]
&\qquad
   + \frac{\innerproduct{Ric_\omega}{\Rdeter}}{8\pi^2}
   + \frac{\Delta_\omega r}{96\pi^2}
   - \frac{|Ric_\omega|^2_\omega}{24\pi^2}
   + \frac{|R^{TM}_{\omega}|^{2}_\omega}{96\pi^2}
\Bigg\}\innerproduct{\partial f}{\partial\bar{g}} \\[8pt]
&+ b_0\cdot\frac{r-2\hat{r}}{32\pi^3}\Bigg\{
   \innerproduct{D^{1,0}\partial f}{D^{1,0}\partial\bar{g}}
   + \innerproduct{Ric_\omega}{\bar\partial\bar{f}\wedge\partial\bar{g}}
\Bigg\} \\[8pt]
&+ \frac{b_0}{8\pi^3}\Bigg\{
   \sum_{j=1}^n\innerproduct{D^{0,1}\bar{\partial}g(\overline{e_j})\wedge D^{1,0}\partial f(e_j)}{\Rdeter}
   - \innerproduct{R\circ\Rdeter}{\bar\partial\bar{f}\wedge\partial\bar{g}}
\Bigg\} \\[8pt]
&- \frac{b_0}{16\pi^3}\sum_{j=1}^n\innerproduct{D^{0,1}\bar{\partial}g(\overline{e_j})\wedge D^{1,0}\partial f(e_j)}{Ric_\omega}
+ \frac{b_0}{8\pi^3}\innerproduct{R\circ Ric_\omega}{\bar\partial\bar{f}\wedge\partial\bar{g}} \\[8pt]
&- \frac{b_0}{16}\Bigg\{
   \lap3(fg)
   + \frac{3}{\pi^3}\sum_{j=1}^n\innerproduct{Ric_\omega}{D^{0,1}\bar\partial\bar{f}(\overline{e_j})\wedge D^{1,0}\partial \bar{g}(e_j)} \\[3pt]
&\qquad
   - \frac{2}{\pi^3}\innerproduct{R}{D^{0,1}\bar{\partial}\bar{f}\,\widetilde{\otimes}\,D^{1,0}\partial\bar{g}}
   + \frac{1}{2\pi^3}\innerproduct{\bar{\partial}\partial(r-k)}{\bar\partial\bar{f}\wedge\partial\bar{g}} \\[3pt]
&\qquad
   + \frac{2}{\pi^3}\innerproduct{R^{2}}{\bar\partial\bar{f}\wedge\partial\bar{g}}
   + \frac{2}{\pi^3}\innerproduct{Ric_\omega^2}{\bar\partial\bar{f}\wedge\partial\bar{g}} \\[3pt]
&\qquad
   + \frac{2}{\pi^3}\Bigg(
       \innerproduct{D^{0,1}Ric_\omega}{D^{0,1}\bar{\partial}\bar{f}\otimes\partial\bar{g}}
       + \innerproduct{D^{0,1}\bar{\partial}g\otimes\partial f}{D^{0,1}Ric_\omega}
     \Bigg)
\Bigg\}.
\end{aligned}
\end{equation}
\end{lemma}
%Terms in $b_{2,C_{1}(f,g)}$ are the followings:

We now explain the cancellation of the terms. Recall that $b_{1,C_2(f,g)}$ and $b_{2,C_1(f,g)}$ are given by \eqref{eq:pm7b1c2} and \eqref{eq:pm8b2c1} respectively. Let $J$ be the sum of \eqref{eq:pm1}, \eqref{eq:pm2}, \eqref{eq:pm3}, \eqref{eq:pm4}, \eqref{eq:pm5}, and \eqref{eq:pm6}. All six expressions contain terms proportional to $\innerproduct{\partial f}{\partial\bar{g}}$. From \cite{chinyubtstar}*{(2.10),(2.12), (4.45)--(4.46)} and direct computation, at $z=0$ we have the following two identities 
\begin{align}
     \Delta_0^2\phi_1&=-\frac{r}{2\pi},\label{eq:Ij1}\\
 \pi^2\left(-\frac{\Delta_0^3\phi_1}{48}
             +\frac{\Delta_0^4(\phi_1^2)}{384}\right)
 &=\frac{r^2}{256}-\frac{\Delta_\omega r}{192}
   +\frac{| Ric_\omega|_\omega^2}{48}
   -\frac{|R^{TM}_\omega|_\omega^2}{192}.\label{eq:Ij2}
\end{align}
We use \eqref{eq:Ij1} in \eqref{eq:pm3} and \eqref{eq:pm5}, and \eqref{eq:Ij2} for the contributions of $\Delta_0^3\phi_1$ and $\Delta_0^4(\phi_1^2)$ in \eqref{eq:pm5} and \eqref{eq:pm6}. Here $\Delta_0^2\phi=\Delta_0^2\phi_1$ from \eqref{eqn:setting}. In particular, \eqref{eq:Ij1} gives $k(0)=0$ in \eqref{eq:defofk}.
Hence the terms in $J$ proportional to
$\innerproduct{\partial f}{\partial\bar g}$ sum to
$\frac{b_2}{2\pi}\innerproduct{\partial f}{\partial\bar g}$,
which cancels the first term in \eqref{eq:pm8b2c1}.

We first investigate the cancellations involving $b_{1,C_2(f,g)}$. Since $\pi^2\Delta_0^2(fg)=\innerproduct{D^{1,0}\partial f}{D^{1,0}\partial\bar{g}}$ at $z=0$, the terms involving $\Delta_0^2(fg)$ in \eqref{eq:pm2}, \eqref{eq:pm4}, and \eqref{eq:pm5} cancel with the corresponding terms in \eqref{eq:pm7b1c2} and \eqref{eq:pm8b2c1}.

The terms involving $\innerproduct{\Rdeter}{\bar\partial\bar{f}\wedge\partial\bar{g}}$ in \eqref{eq:pm2}, \eqref{eq:pm4}, and \eqref{eq:pm5} cancel with the term involving $\innerproduct{\bar\partial g\wedge\partial f}{\Rdeter}$ in \eqref{eq:pm7b1c2}.

The terms involving $\innerproduct{R^2}{\bar\partial\bar{f}\wedge\partial\bar{g}}$ in \eqref{eq:pm6}, \eqref{eq:pm7b1c2}, and \eqref{eq:pm8b2c1} cancel.

Similarly, the terms involving $\sum_{j=1}^n\innerproduct{D^{0,1}\bar\partial g(\overline{e_j})\wedge D^{1,0}\partial f(e_j)}{Ric_\omega}$ in \eqref{eq:pm5} and \eqref{eq:pm7b1c2} cancel with the two corresponding terms in \eqref{eq:pm8b2c1}.
For each of the two contractions involving $D^{0,1}Ric_\omega$, the contributions from \eqref{eq:pm5}, \eqref{eq:pm7b1c2}, and \eqref{eq:pm8b2c1} also cancel.
The terms involving $Ric_\omega\circ\Rdeter+\Rdeter\circ Ric_\omega$ and $\bar\partial\partial(\hat r-\hat k)$ in \eqref{eq:pm7b1c2} cancel with the corresponding terms in \eqref{eq:pm5} and \eqref{eq:pm4}, respectively.

We next consider the remaining cancellations involving $b_{2,C_1(f,g)}$.
In \eqref{eq:pm3}, \eqref{eq:pm5}, and \eqref{eq:pm6}, the terms involving $\innerproduct{Ric_\omega}{\bar\partial\bar{f}\wedge\partial\bar{g}}$ cancel with the corresponding term in \eqref{eq:pm8b2c1}.
The terms involving $R\circ\Rdeter$ and $\bar\partial\partial(r-k)$ in \eqref{eq:pm5} cancel with their counterparts in \eqref{eq:pm8b2c1}.
The same holds for the terms involving $R\circ Ric_\omega$ and $Ric_\omega^2$ in \eqref{eq:pm6} and \eqref{eq:pm8b2c1}.

Finally, the terms involving the first derivatives of $r$ and $\hat r$ in \eqref{eq:pm2}, \eqref{eq:pm4}, and \eqref{eq:pm5} cancel.

Five groups of terms remain.
Both $\Delta_0^3(fg)$ and $\sum_{j=1}^n\innerproduct{D^{0,1}\bar\partial g(\overline{e_j})\otimes D^{1,0}\partial f(e_j)}{\Rdeter}$ receive contributions from \eqref{eq:pm4}, \eqref{eq:pm7b1c2}, and \eqref{eq:pm8b2c1}.
The term involving $\innerproduct{(\Rdeter)^2}{\bar\partial\bar{f}\wedge\partial\bar{g}}$ comes only from \eqref{eq:pm4}.
The terms involving $\innerproduct{R}{D^{0,1}\bar\partial\bar{f}\,\widetilde{\otimes}\,D^{1,0}\partial\bar{g}}$ come from \eqref{eq:pm5}, \eqref{eq:pm7b1c2}, and \eqref{eq:pm8b2c1}.
The two terms involving $D^{0,1}\Rdeter$ come from \eqref{eq:pm4} and \eqref{eq:pm7b1c2}.

From Lemma \ref{lemma:localcomputeforcoefficients}, by considering only holomorphic derivatives on $f$ and anti-holomorphic derivatives on $g$ we have $\Delta_0^3(fg)(0)=\frac{1}{\pi^3}\langle(D^{1,0})^2\partial f,(D^{1,0})^2\partial\overline{g}\rangle_\omega(0).$

Recall that under the assumption in Remark \ref{rmk:assumptionfg}, we have $b_{3,f,g}(0)=0$ and $b_{3,fg}(0)=J$. By substituting \eqref{eq:pm1}, \eqref{eq:pm2}, \eqref{eq:pm3}, \eqref{eq:pm4}, \eqref{eq:pm5}, \eqref{eq:pm6}, \eqref{eq:pm7b1c2}, and \eqref{eq:pm8b2c1} in \eqref{eqn:b3recur}, we obtain
\begin{equation}
\begin{split}
     b_0\cdot C_3(f,g)=b_{0,C_3(f,g)}&=b_{3,f,g}-b_{3,fg}-b_{2,C_{1}(f,g)}-b_{1,C_{2}(f,g)}\\
     &= -J-b_{2,C_{1}(f,g)}-b_{1,C_{2}(f,g)}\\
     &=b_0\cdot F,
\end{split}
\end{equation}
where $F$ denotes the remaining terms of the above cancellation, which consist of globally defined functions. 

Dividing by $b_0(0)>0$ gives \eqref{eqn:main} at $p$ under the assumptions of Remark~\ref{rmk:assumptionfg}. For arbitrary smooth $f$ and $g$, take Taylor polynomials at $p$ of sufficiently large degree. Keep only the nonconstant terms purely in $z$ and $\bar{z}$, respectively, and multiply each resulting polynomial by a cutoff function equal to $1$ near $p$.
Because $C_3$ is a bidifferential operator, these substitutions leave the left-hand side of \eqref{eqn:main} unchanged at $p$ by Remark~\ref{rmk:assumptionfg}, and the same clearly holds for the right-hand side directly from the derivatives. As $p$ is arbitrary, the proof is complete.

\begin{remark}[Polarized case and flat case]\upshape
    If $\Theta=\omega$, then $\Rdeter=Ric_\omega$ and $r=\hat{r}$. In this case, the coefficients reduce to those in the polarized K\"ahler setting, which were computed in \cite{Xu2012An}*{Example~4.3} using combinatorial techniques. To compare Xu's result, let $e_1,\ldots,e_n$ be a local orthonormal frame of $T^{1,0}M$ with respect to $\omega$. Set $u_j=\frac{e_j}{\sqrt{2\pi}}$ for $1\leq j\leq n$. Then $u_1,\ldots,u_n$ form an orthonormal frame with respect to $2\pi\omega$. Note that this constant rescaling leaves the Chern connection unchanged. In this frame, Xu's curvature components are
$$ \mathcal R_{i\bar j k\bar l}=-2\pi R(\bar u_j,u_i,\bar u_l,u_k),\qquad \mathcal R_{i\bar j}= Ric_\omega(\bar u_j,u_i).
$$
A semicolon denotes covariant differentiation in this frame, and repeated indices are summed. Formula \eqref{eqn:main} then becomes
\begin{equation}
\begin{split}
    C_3(f,g)={}&-\tfrac16 f_{;ijk}g_{;\bar i\bar j\bar k}-\mathcal R_{i\bar j} f_{;jk}g_{;\bar i\bar k}-\tfrac14\mathcal R_{i\bar j k\bar l}f_{;jl}g_{;\bar i\bar k}\\
 &-\tfrac12\mathcal R_{i\bar j;\bar k}f_{;jk}g_{;\bar i}-\tfrac12\mathcal R_{i\bar j;k} f_{;j}g_{;\bar i\bar k}-\mathcal R_{i\bar j}\mathcal R_{k\bar i} f_{;j}g_{;\bar k}.
\end{split}
\end{equation}
This agrees term by term with \cite{Xu2012An}*{Example~4.3}.

Suppose that $\omega=\Theta$, and $\omega$ is flat in a neighborhood of a point $p$. We choose local holomorphic coordinates and a local holomorphic frame of $L$ such that $$|s|^2_{h^L}=e^{-|z|^2},\quad\Theta=\omega=\frac{i}{2\pi}\sum_{j=1}^ndz_j\wedge d\overline{z_j}.$$ Then the curvature terms vanish, and the fourth coefficient of the star product reduces to
$$-\sum_{i,j,k=1}^n\frac{1}{3!}
    \frac{\partial^3 f}{\partial z_i\partial z_j\partial z_k}
    \frac{\partial^3 g}
    {\partial\overline{z_i}\partial\overline{z_j}\partial\overline{z_k}}(p),$$
which agrees with the corresponding coefficient of the Wick-type Moyal product on Euclidean space.
\end{remark}
\begin{remark}[Complex dimension one case]\upshape Suppose $\dim_\C M=1$. In this case, all curvature tensors are determined by their single component with respect to a local orthonormal frame.  Let $e$ be an orthonormal frame of $T^{1,0}M$. Then we have $$\Rdeter(\overline{e},e)=\frac{\hat{r}}{2},\quad Ric_\omega(\overline{e},e)=\frac{r}{2}=-R(\overline{e},e,\overline{e},e).$$ Hence, the curvature terms in the formula for $C_3$ reduce to scalar multiples of the corresponding covariant derivatives of $f$ and $g$. The fourth coefficient therefore becomes 
\begin{equation}\label{eqn:c3surface}
    \begin{split}
        C_3(f,g)&=-\frac{1}{48\pi^3}\innerproduct{(D^{1,0})^2\partial f}{(D^{1,0})^2\partial \overline{g}}\\
        &\quad -\frac{r+4\hat{r}}{64\pi^3}\innerproduct{D^{1,0}\partial f}{D^{1,0}\partial\overline{g}}\\
        &\quad -\frac{\hat{r}^2}{32\pi^3}\innerproduct{\partial f}{\partial \overline{g}}\\
        &\quad -\frac{1}{32\pi^3}\big(\innerproduct{\partial\hat{r}\otimes\partial f}{D^{1,0}\partial\overline{g}}+\innerproduct{D^{1,0}\partial f}{\partial\hat{r}\otimes\partial\overline{g}}\big).
    \end{split}
\end{equation}
\end{remark}
\begin{example}\label{ex:cp1}\upshape
    Let $M=\C \mathbb{P}^1$ and let $L=\mathcal{O}(1)$ be equipped with the Fubini-Study metric. Fix $p\in M$ and choose homogeneous coordinates $[Z_0:Z_1]$ associated with an orthonormal basis of $\C^2$ such that $p=[1:0]$. On $U=\{Z_0\neq0\}$, put $z=Z_1/Z_0$, so that $z(p)=0$. The global section $s=Z_0$ of $L$ is a holomorphic frame on $U$, and
    $$|s(z)|^2_{h^L}=\frac{1}{1+|z|^2},\ \text{and}\quad \omega=\frac{i}{2\pi(1+|z|^2)^2}dz\wedge d\overline{z}.$$
    For $a>-1$, we consider a family of Hermitian metrics on $M$
    $$\Theta_a:=
\left(
1+a\cdot\frac{|Z_1|^2}{|Z_0|^2+|Z_1|^2}
\right)\omega
=\left(1+a\cdot\frac{|z|^2}{1+|z|^2}\right)\omega.$$
    A direct computation gives 
    $$r
=8\pi,\qquad
\hat r=4\pi\left(
3-\frac{(1+a)(1+|z|^2)^2}{(1+(1+a)|z|^2)^2}
\right).$$
In particular, at $z=0$, we have
$$r(0)=8\pi,\qquad
\hat r(0)=4\pi(2-a),\qquad
\partial\hat r(0)=0.$$
By \eqref{eq:c1}, \eqref{eq:c2} and \eqref{eqn:c3surface}, we obtain

\begin{equation}
\begin{split}
C_1(f,g)(0) &=-\frac{\partial f}{\partial z}\frac{\partial g}{\partial\ol z},\\
C_2(f,g)(0) &=\frac{1}{2}\frac{\partial^2 f}{\partial z\partial z}\frac{\partial^2 g}{\partial\ol z\partial\ol z}
+(2-a)\frac{\partial f}{\partial z}\frac{\partial g}{\partial\ol z},\\
C_3(f,g)(0)
&=-\frac16\frac{\partial^3 f}{\partial z\partial z\partial z}\frac{\partial^3 g}{\partial\ol z\partial\ol z\partial\ol z}-\frac{5-2a}{2}\frac{\partial^2 f}{\partial z\partial z}\frac{\partial^2 g}{\partial\ol z\partial\ol z}
-(2-a)^2\frac{\partial f}{\partial z}\frac{\partial g}{\partial\ol z},
\end{split}
\end{equation}
where all derivatives are evaluated at $z=0$. 
In particular, by taking $f=z^2$ and $g=\bar z^2$ near the origin, we have
$$
C_1(f,g)(0)=0,\qquad
C_2(f,g)(0)=2,\qquad
C_3(f,g)(0)=-10+4a.
$$
Note that when $a=0$, $\Theta_0=\omega$, we recover the polarized case.
\end{example}
\begin{remark}[Polarized twisting line bundle]
\label{coroproof}\upshape
We explain how to obtain the fourth coefficient for the polarized twisting line bundle case in Corollary \ref{Corollary} from our computation. Let $E$ be a holomorphic line bundle over $M$. Fix $p\in M$ and let $U$ be a trivializing neighborhood of $E$ containing $p.$ Choose a local holomorphic frame $\mathbf{1}_{E|_U}$ such that $|\mathbf{1}_{E}|_{h^E}^2=e^{-\varphi}$ where $\varphi\in\cC^{\infty}(U)$. Define on $U$ a Hermitian metric $\Theta_U$ on $T^{1,0}M$ by
$$(\Theta_U)_{ij}= e^{-\frac{\varphi}{n}}\omega_{ij}.
$$
Then
$$V_{\Theta_U}=\det\big((\Theta_U)_{ij}\big)=
    e^{-\varphi}V_\omega,
$$
and consequently
$$dv_{\Theta_U}=e^{-\varphi}dv_\omega.$$
Thus, for any $u,v\in \cC^\infty_0(U,L^k)$, we have
\begin{equation*}
\begin{split}
\langle u\otimes\mathbf 1_{E|_U},
v\otimes\mathbf 1_{E|_U}\rangle_{(h^L)^k\otimes h^E}
\,dv_\omega
&=
e^{-\varphi}\langle u,v\rangle_{(h^L)^k}\,dv_\omega\\&=
\langle u,v\rangle_{(h^L)^k}\,dv_{\Theta_U}.
\end{split}
\end{equation*}
Hence, the two local $L^2$ structures agree under the holomorphic trivialization of $E$.
To apply Theorem~\ref{thm:main}, we extend $\Theta_U$ to a global Hermitian metric by choosing neighborhoods
$U_0\Subset U$ around $p$
and a function $\chi\in\cC^\infty_0(U)$ such that $0\leq\chi\leq1$ and $\chi\equiv1$ on $U_0$. Define a global Hermitian metric $\widetilde{\Theta}$ on $T^{1,0}M$ by $\widetilde{\Theta}=\chi\Theta_U+(1-\chi)\omega,$ and $\widetilde{\Theta}=\Theta_U$ on $U_0$.

By the localization of the Bergman kernel and the local asymptotic expansions of the Toeplitz kernels and their compositions, the corresponding coefficients at \(p\) depend only on the local geometric data. See \cite{mamabtqkahler}*{Theorem 0.3, Remark 0.5 and Lemma 2.2}. Therefore, the coefficient $C_3(f,g)(p)$ for the twisted problem can be computed by applying Theorem~\ref{thm:main} to the untwisted problem with the auxiliary metric $\widetilde{\Theta}$.

On $U_0$, we have $V_{\widetilde{\Theta}}=e^{-\varphi}V_\omega.$
Using the definitions of $R_{\widetilde{\Theta}}^{\det}$, $Ric_\omega$, and $R^E$, we obtain
\begin{equation*}
\begin{split}
    R_{\widetilde{\Theta}}^{\det}
    =
    -\bar{\partial}\partial
    \log V_{\widetilde{\Theta}}
    =
    -\bar{\partial}\partial
    (\log V_\omega-\varphi)
    =
    Ric_\omega+\bar{\partial}\partial\varphi
    =
    Ric_\omega-R^E.
\end{split}  
\end{equation*}
Substituting these identities into the formula for $C_3$ in Theorem~\ref{thm:main} gives the asserted formula at $p$.

Finally, the construction is independent of the choice of the local holomorphic frame. Indeed, if
\(\mathbf{1}'_{E|_U}=h\,\mathbf{1}_{E|_U},\)
where $h$ is a nonvanishing holomorphic function, then
$\varphi'=\varphi-\log|h|^2.$
Since $\bar{\partial}\partial\log|h|^2=0,$
we have
$\bar{\partial}\partial\varphi'=\bar{\partial}\partial\varphi=-R^E.$
Thus, the resulting expression depends only on the globally defined curvature $R^E$ and not on the chosen trivialization. Since $p\in M$ is arbitrary, the formula holds globally on $M$.
\end{remark}
\begin{example}[Twisting by $L^m$]\upshape
Let $m\in\Z$ be fixed and equip $E=L^m$ with the induced Hermitian metric. We consider the Toeplitz operators $T^{(k),L^m}_f$ defined by the Bergman projection $\Pi^{(k)}:L^{2}(M,L^k\otimes L^m)\rightarrow H^0(M,L^k\otimes L^m).$ As in the setting in Corollary \ref{Corollary},
 we have
 \begin{equation}
         R^E:=R^{L^m}=mR^L=-2\pi m i\omega.
 \end{equation}
For the orthonormal basis $\{e_j\}_{j=1}^n$ on $T^{1,0}M$ with respect to $\innerproduct{\cdot}{\cdot}$, we have 
\begin{equation}\label{eq:lmtwist1}
    R^{E}(\overline{e_i},e_j)=-2\pi m\delta_{ij}.
\end{equation}
Under the identification of \eqref{eq:isomof11formandoperator} and \eqref{eq:isombetweenendand11form}, we have $$A_{R^{L^m}}=-2\pi m \mathrm{Id}_{T^{1,0}M}.$$ Under the identification in \eqref{eq:isomof11formandoperator}, the identity endomorphism corresponds to the $(1,1)$-form $
i\omega$.
We see that
\begin{equation}\label{eq:lmtwist2}
    (Ric_\omega- R^{L^m})^2=Ric_\omega^2+4\pi m Ric_\omega+4\pi^2 m^2\mathrm{Id}.
\end{equation}
Since $\nabla\omega=0,$ we have 
\begin{equation}\label{eq:lmtwist3}
    D^{0,1}R^{L^m}=0.
\end{equation}
Let $f$ and $g$ be smooth functions on $M$,
we denote $C^{L^m}_3(f,g)$ the twisting coefficient of $C_3(f,g)$ for the polarized case. From \eqref{eqn:main} and \eqref{eq:corollary}, \eqref{eq:lmtwist2} and \eqref{eq:lmtwist3}, we have
\begin{multline}
     C^{L^m}_3(f,g)-C_3(f,g)= \frac{-1}{8\pi^3}\Bigg(\sum_{j=1}^n\innerproduct{D^{0,1}\bar{\partial}g(\overline{e_j})\otimes D^{1,0}\partial f(e_j)}{-mR^L}\\+\innerproduct{4\pi mRic_\omega+m^2(R^{L})^2}{\bar\partial \bar{f}\wedge\partial\bar{g}}\Bigg).
\end{multline}
From \eqref{eq:lmtwist1} we have 
\begin{equation}\label{eq:lmtwist4}
    \begin{split}
        \sum_{j=1}^n\innerproduct{D^{0,1}\bar{\partial}g(\overline{e_j})\otimes D^{1,0}\partial f(e_j)}{-mR^L}&=2\pi m\innerproduct{D^{1,0}\partial f}{D^{1,0}\partial \bar{g}},\\
        \innerproduct{m^2(R^L)^2}{\bar\partial \bar{f}\wedge\partial\bar{g}}&=4\pi^2m^2\innerproduct{\partial f}{\partial \bar{g}}.
    \end{split}
\end{equation}
From \eqref{eq:c1}, \eqref{eq:c2}, and \eqref{eq:lmtwist4}, we have 
\begin{equation}\label{eq:lmresult}
    C^{L^m}_3(f,g)=C_3(f,g)-2mC_2(f,g)+m^2C_1(f,g).
\end{equation}

On the other hand, since $L^2(M,L^k\otimes L^m)\cong L^2(M,L^{k+m})$ and $ H^{0}(M,L^k\otimes L^m)\cong H^0(M,L^{k+m}),$ we have
\begin{equation}\label{eq:lmtwist5}
    T^{(k),L^m}_f=T^{(k+m)}_f
\end{equation}
for every $f\in\cC^\infty(M).$
Expanding in powers of $k^{-1}$ we obtain
\begin{equation*}
    \begin{split}
        \frac{1}{k+m}&=\frac{1}{k}-\frac{m}{k^2}+\frac{m^2}{k^3}+O(k^{-4}),\\
        \frac{1}{(k+m)^2}&=\frac{1}{k^2}-\frac{2m}{k^3}+O(k^{-4}),\\
        \frac{1}{(k+m)^3}&=\frac{1}{k^3}+O(k^{-4}).
    \end{split}
\end{equation*}
Applying \eqref{eq:lmtwist5} to the composition of two Toeplitz operators and comparing the coefficients of $k^{-3}$ in the two asymptotic expansions, we obtain \eqref{eq:lmresult} again.

In particular, for the functions $f=z^2$ and $g=\ol{z}^2$ in Example \ref{ex:cp1} with $a=0$, we obtain $C_3^{L^m}(f,g)(0)=-10-4m.$
\end{example}
\appendix
\section{Details of the computations in Section 4}
We give the details of the following computations in the proof of Theorem \ref{thm:main}. In \eqref{eq:pm4} and \eqref{eq:pm5}, we determine the multiplicities of the terms obtained by applying $\Delta_0^3$ and $\Delta_0^4$, respectively. In \eqref{eq:b1c2eq2} and \eqref{eq:b2c14}, we separate the terms arising from the differentiation of $h^{ij}$. These computations explain, in particular, why the terms involving $\bar\partial\partial(\hat r-\hat k)$ and $\bar\partial\partial(r-k)$ cancel in \eqref{eqn:b3recur}.

We begin with the evaluation of \eqref{eqn:rem2}, which requires the derivatives of both $b_0$ and $b_1$. The derivatives of $b_0$ are also needed in \eqref{eqn:rem4} and \eqref{eqn:rem5}.

We use the coordinates in \eqref{eqn:setting}. As in Remark \ref{rmk:assumptionfg}, we assume $f$ is holomorphic and $g$ is anti-holomorphic near $0$, with $f(0)=g(0)=0$. For simplicity, we write 
$$ \partial_i=\frac{\partial}{\partial z_i},\quad \partial_{\overline{i}}=\frac{\parital}{\parital \overline{z}_i},\quad \Delta_0=\sum_{i=1}^n\frac{1}{\lambda_i}\parital_i\partial_{\overline{i}}.
$$
Unless otherwise indicated, we evaluate the expressions at $z=0$ after differentiation. 

\textbf{Derivatives of $b_0$ and $b_1$.}
We write $b_j(0)=b_j(0,0)$ for $j\geq 0$.
We recall the formulas for the derivatives of $b_0$ and $b_1$
from \cite{chinyubtstar}*{Lemmas~4.3 and~4.4}
and write them in terms of $\log\V$.
On the diagonal we have
$$
b_0(z,z)=\frac{V_\omega(z)}{\V(z)},\quad
b_1(z,z)=\frac{1}{8\pi}b_0(z,z)(2\hat r-r)(z).
$$
By \eqref{eq:biproperties}, $\partial_{\bar z_i}b_l(z,w)$ and $\partial_{w_i}b_l(z,w)$ vanish to infinite order along the diagonal $z=w$. Thus, when we differentiate $b_l(z,z)$, only the first argument contributes to purely holomorphic derivatives, and only the second to purely anti-holomorphic derivatives. Since $\V(0)=1$ and the first and the pure second derivatives of $V_\omega$ vanish at $0$ by \eqref{eqn:setting}, we obtain
\begin{equation}\label{eq:app54jets}
\begin{split}
 \left.\partial_i b_0(z,0)\right|_{z=0}&=-b_0(0)(\partial_i\log V_\Theta)(0),\\
 \left.\partial_{\bar i} b_0(0,z)\right|_{z=0}&=-b_0(0)(\partial_{\bar i}\log V_\Theta)(0),\\
 \left.\partial_i\partial_j b_0(z,0)\right|_{z=0}&=b_0(0)\big((\partial_i\log V_\Theta)(\partial_j\log V_\Theta)-\partial_i\partial_j\log V_\Theta\big)(0),\\
 \left.\partial_{\bar i}\partial_{\bar j} b_0(0,z)\right|_{z=0}&=b_0(0)\big((\partial_{\bar i}\log V_\Theta)(\partial_{\bar j}\log V_\Theta)-\partial_{\bar i}\partial_{\bar j}\log V_\Theta\big)(0),\\
 \left.\partial_i b_1(z,0)\right|_{z=0}&=\frac{b_0(0)}{8\pi}\big(\partial_i(2\hat r-r)\big)(0)-b_1(0)(\partial_i\log V_\Theta)(0),\\
 \left.\partial_{\bar i} b_1(0,z)\right|_{z=0}&=\frac{b_0(0)}{8\pi}\big(\partial_{\bar i}(2\hat r-r)\big)(0)-b_1(0)(\partial_{\bar i}\log V_\Theta)(0).
\end{split}
\end{equation}
For $\widetilde{\V}(z)=V_\Theta(z)b_0(0,z)b_0(z,0)$ this gives $\widetilde{\V}(0)=b_0(0)^2$ and
\begin{equation}\label{eq:app54V}
\begin{aligned}
 \partial_i\widetilde{\V}&=\partial_{\bar i}\widetilde{\V}
 =\partial_i\partial_j\widetilde{\V}
 =\partial_{\bar i}\partial_{\bar j}\widetilde{\V}=0,\\
 \partial_{\bar i}\partial_j\widetilde{\V}
 &= b_0(0)^2\partial_{\bar i}\partial_j\log V_\Theta
 =-b_0(0)^2[\Rdeter]_{ij}.
\end{aligned}
\end{equation}
Since the mixed derivatives of $\log b_0(z,0)$ and $\log b_0(0,z)$ vanish by \eqref{eq:biproperties}, all the mixed derivatives of $\log\widetilde{\V}$ at $0$ agree with those of $\log \V$. 

\textbf{Expansion of $\Delta_0^2(\V fg(b_1(0,z)b_0(z,0)+b_1(z,0)b_0(0,z)))$.}
The term \eqref{eqn:rem2} is obtained from
\eqref{eq:bifrecurrence} in Theorem~\ref{thm:bjfrecurrence}
with symbol $fg$ by taking $i=3$, $m=\nu=2$ and $\mu=0$.
Let
\begin{equation*}
    \begin{split}
        A(z):=&\V(z)\big(b_1(0,z)b_0(z,0)+b_1(z,0)b_0(0,z)\big)\\
        =&\widetilde{\V}(z)\Big(\frac{b_1(0,z)}{b_0(0,z)}+\frac{b_1(z,0)}{b_0(z,0)}\Big),
    \end{split}
\end{equation*} 
We have $A(0)=2b_0(0)b_1(0)$.
By \eqref{eq:biproperties}, all mixed derivatives of
$\frac{b_1(0,z)}{b_0(0,z)}$ and $\frac{b_1(z,0)}{b_0(z,0)}$ vanish at $0$.
From \eqref{eq:app54jets} and \eqref{eq:app54V} we obtain
\begin{equation*}
    \begin{aligned}
 \partial_i A&=\frac{b_0(0)^2}{8\pi}\partial_i(2\hat r-r),&
 \partial_{\bar i} A&=\frac{b_0(0)^2}{8\pi}\partial_{\bar i}(2\hat r-r),\\
 \partial_{\bar i}\partial_j A&=-2b_0(0)b_1(0)[\Rdeter]_{ij},&
 \Delta_0 A&=-\frac{b_0(0)b_1(0)}{\pi}\hat r .
\end{aligned}
\end{equation*}
When two derivatives act on \(A\) in \eqref{eqn:rem22}, they belong either to the same pair or to different pairs, with two choices in each case. Their contributions are
$$  \frac{1}{4b_0(0)}\Big(
 \Delta_0(fg)\Delta_0 A+\sum_{i,j=1}^n\frac{1}{\lambda_i\lambda_j}(\partial_i f)(\partial_{\overline j}g)(\partial_{\overline i}\partial_j A)\Big).
$$
Since $h^{ij}(0)=\pi\delta^{ij}\lambda_i^{-1}$, writing the sum in the second term as a pairing introduces a factor of $\pi^{-2}$. Thus the coefficient of $\innerproduct{\Rdeter}{\bar\partial\bar f\wedge\partial\bar g}$ in \eqref{eq:pm2} is
\begin{equation*}
 \frac{1}{4b_0(0)}\cdot\frac{-2b_0(0)b_1(0)}{\pi^2}
 =-\frac{b_1(0)}{2\pi^2}
 =-\frac{b_0(0)}{8}
 \left(\frac{\hat r}{\pi^3}-\frac{r}{2\pi^3}\right).
\end{equation*}
Substituting $A(0)$ and its first derivatives in \eqref{eqn:rem22} gives the remaining terms of \eqref{eq:pm2}.

\textbf{Expansion of $\Delta_0^3(\V fg\,b_0(0,z)b_0(z,0))$.}
To derive \eqref{eq:pm4} from \eqref{eqn:rem4}, we compute $\Delta_0^3(fg\widetilde{\V})$. We distinguish the three pairs of derivatives in $\Delta_0^3$. Let $\alpha$ be the number of holomorphic derivatives acting on $f$, $\beta$ the number of anti-holomorphic derivatives acting on $g$, and $\gamma$ the number of pairs with one derivative acting on $f$ and the other on $g$. The remaining derivatives act on $\widetilde{\V}$. 
We choose the $\alpha$ pairs first, then $\gamma$ of these and $\beta-\gamma$ of the remaining pairs for $g$. Thus, the multiplicity is $\binom{3}{\alpha}\binom{\alpha}{\gamma}\binom{3-\alpha}{\beta-\gamma}$. Since $f$ and $g$ vanish at $0$, we must have $\alpha,\beta\geq1.$ By \eqref{eq:app54V}, for a nonzero contribution, we must have $\alpha=3$ if and only if $\beta=3$. Therefore, the contributions to $\Delta_0^3(fg\widetilde{\V})$ are
\begin{equation}\label{eq:app54pairs}
    \begin{aligned}
&b_0(0)^2\Delta_0^3(fg),\quad
3\,\Delta_0^2(fg)\,\Delta_0\widetilde{\V},\quad
3\,\Delta_0(fg)\,\Delta_0^2\widetilde{\V},\\
&6\sum_{i,j}
 \frac{(\partial_i\partial_{\bar j}\Delta_0(fg))
       (\partial_{\bar i}\partial_j\widetilde{\V})}{\lambda_i\lambda_j},\quad
6\sum_{i,j}
 \frac{(\partial_i f)(\partial_{\bar j}g)
       (\partial_{\bar i}\partial_j\Delta_0\widetilde{\V})}{\lambda_i\lambda_j},\\
&6\sum_i
 \frac{(\partial_i\Delta_0(fg))(\partial_{\bar i}\Delta_0\widetilde{\V})}{\lambda_i},\quad
6\sum_i
 \frac{(\partial_{\bar i}\Delta_0(fg))(\partial_i\Delta_0\widetilde{\V})}{\lambda_i},\\
&3\sum_{i,j,k}
 \frac{(\partial_i\partial_j f)(\partial_{\bar k}g)
       (\partial_{\bar i}\partial_{\bar j}\partial_k\widetilde{\V})}
      {\lambda_i\lambda_j\lambda_k},\quad\text{and}\quad
3\sum_{i,j,k}
 \frac{(\partial_k f)(\partial_{\bar i}\partial_{\bar j}g)
       (\partial_i\partial_j\partial_{\bar k}\widetilde{\V})}
      {\lambda_i\lambda_j\lambda_k}.
\end{aligned}
\end{equation}
Their sum divided by $48b_0(0)$ gives \eqref{eq:rem44}.

We now evaluate the derivatives of $\widetilde{\V}$ in \eqref{eq:app54pairs}. Since its first derivatives vanish, we have 
\begin{equation}\label{eq:appthirdmixedderivativeofvtheta}  \frac{\partial_{\ol i}\partial_{\ol j}\partial_k\widetilde{\V}}{b_0(0)^2}
 =-\partial_{\ol i}[\Rdeter]_{jk},\quad
 \frac{\partial_i\partial_j\partial_{\ol k}\widetilde{\V}}{b_0(0)^2}
 =-\partial_i[\Rdeter]_{kj}.
\end{equation}
We set $i=j=a$ in the second line of \eqref{eq:app54V} and
$j=k=a$ in \eqref{eq:appthirdmixedderivativeofvtheta}, keeping
$i$ fixed in the latter. We then sum over $a$ with factors
$\lambda_a^{-1}$. Since $h^{ab}(0)=\pi\delta^{ab}\lambda_a^{-1}$,
this is $\pi^{-1}$ times the trace at $0$ as in \eqref{eq:omegatrace}.
By \eqref{eq:rdetglobal} and \eqref{eq:khatdef},
\begin{equation*}
    \sum_{a=1}^n \frac{[\Rdeter]_{aa}(z)}{\lambda_a}
    =-\Delta_0\log V_\Theta(z)
    =\frac{\hat r(z)-\hat k(z)}{2\pi}.
\end{equation*}
Since $\hat k(z)=O(|z|^2)$ by \eqref{eq:khatdef} and
\cite{chinyubtstar}*{(2.11)}, its value and first derivatives
vanish at $0$. Thus we obtain
\begin{equation}\label{eq:app2and3derivativewithdeltaonvtheta} \frac{\Delta_0\widetilde{\V}}{b_0(0)^2}=-\frac{\hat r}{2\pi},\qquad
 \frac{\partial_i\Delta_0\widetilde{\V}}{b_0(0)^2}
 =-\frac{\partial_i\hat r}{2\pi},\qquad
 \frac{\partial_{\ol i}\Delta_0\widetilde{\V}}{b_0(0)^2}
 =-\frac{\partial_{\ol i}\hat r}{2\pi}.
\end{equation}
For the fourth derivatives, we have
$$
 \frac{\partial_{\ol i}\partial_j\partial_{\ol a}\partial_b
           \widetilde{\V}}{b_0(0)^2}
 =\partial_{\ol i}\partial_j\partial_{\ol a}\partial_b\log V_\Theta
 +[\Rdeter]_{ij}[\Rdeter]_{ab}
  +[\Rdeter]_{ib}[\Rdeter]_{aj}.
$$
Setting $a=b$ and summing with factors $\lambda_a^{-1}$ gives \eqref{eq:ijkkvtheta}. Using \eqref{eq:khatdef} and \cite{chinyubtstar}*{(2.13)}, we find
\begin{equation}\label{eq:app54traces}
\begin{aligned}
 \frac{\partial_{\ol i}\partial_j\Delta_0\widetilde{\V}}{b_0(0)^2}
 &=-\frac{\partial_{\ol i}\partial_j(\hat r-\hat k)}{2\pi}
   +\frac{\hat r}{2\pi}[\Rdeter]_{ij}
   +\frac{1}{\pi}[(\Rdeter)^2]_{ij},\\
 \frac{\Delta_0^2\widetilde{\V}}{b_0(0)^2}
 &=\frac{1}{\pi^2}\left(\frac{\Delta_\omega\hat r}{4}
 +\langle \Rdeter, Ric_\omega\rangle_\omega
 +\frac{\hat r^2}{4}+|\Rdeter|_\omega^2\right).
\end{aligned}
\end{equation}
Since $h^{ij}(0)=\frac{\pi}{\lambda_i}\delta^{ij}$, for any $(1,1)$-form $Q$ as in Section 2 we have
$$ \sum_{i,j=1}^n\frac{[Q]_{ij}\ap{i}f\ap{\ol j}g}{\lambda_i\lambda_j}=\frac{1}{\pi^2}\innerproduct{Q}{\bar{\partial}\bar{f}\wedge\partial\bar{g}}.
$$ We now express the sums in \eqref{eq:app54pairs} in terms of pairings. Applying \eqref{eq:app54traces}, the term with $\partial_{\bar i}\partial_j\Delta_0\widetilde{\V}$ divided by $b_0(0)^2$ becomes
$$  \frac{6}{\pi^3}\innerproduct{-\frac12\bar\partial\partial(\hat r-\hat k)+\frac{\hat r}{2}\Rdeter+(\Rdeter)^2}{\bar\partial\bar f\wedge\partial\bar g}.
$$
For the term with $\Delta_0(fg)\Delta_0^2\widetilde{\V}$, we use the second identity in \eqref{eq:app54traces} and $\pi\Delta_0(fg)=\innerproduct{\partial f}{\partial\bar{g}}$. By \eqref{eq:app54V} and \eqref{eq:contractof2f2gwithrdeter}, the first sum in the second line of \eqref{eq:app54pairs} gives the contraction of
$\Rdeter$ with the second derivatives of $f$ and $g$. Its coefficient is $-6\pi^{-3}=3(-2\pi^{-3})$ inside the braces in \eqref{eq:pm4}.
We now compare the last two lines of \eqref{eq:app54pairs}. For $(\alpha,\beta)=(2,1)$, the choices $\gamma=1$ and $\gamma=0$ give multiplicities $6$ and $3$, respectively. The same holds for $(\alpha,\beta)=(1,2)$. After factoring out $\frac{b_0(0)}{48}$ in \eqref{eq:pm4}, the coefficients of the pairings involving the first derivatives of $\hat r$ and those involving $D^{0,1}\Rdeter$ are, respectively,
\begin{equation*}
 6\left(-\frac{1}{2\pi}\right)\frac{1}{\pi^2}=-\frac{3}{\pi^3},\qquad 3(-1)\frac{1}{\pi^3}=-\frac{3}{\pi^3}.
\end{equation*}
Here the factors $-(2\pi)^{-1}$ and $-1$ come from \eqref{eq:app2and3derivativewithdeltaonvtheta} and \eqref{eq:appthirdmixedderivativeofvtheta}, respectively. The pairings in the third line involve two factors of metric $h^{ij}$, hence give $\pi^{-2}$. Those in the last line involve three and give $\pi^{-3}$, by \eqref{eq:d01rdeter} and \eqref{eq:d01dbargdf}.

\textbf{Expansion of $\Delta_0^4(\phi_1fg\V b_0(0,z)b_0(z,0))$.} From \eqref{eqn:rem5} to \eqref{eq:pm5}, we must expand the eighth order derivatives. We now distinguish the four pairs of derivatives. Let $\alpha$ and $\beta$ be the number of holomorphic and anti-holomorphic derivatives acting on $\phi_1$, and $\gamma$ be the number of $\Delta_0$ acting entirely on $\phi_1$. By \eqref{eqn:setting} and $f(0)=g(0)=0$, we have $2\leq\alpha,\beta\leq3.$ Therefore, the multiplicity is $\binom{4}{\alpha}\binom{\alpha}{\gamma}\binom{4-\alpha}{\beta-\gamma}$. For $(\alpha,\beta)=(2,2)$, $\gamma$ equals  $2,0,$ and $~1$ which gives the multiplicity $6,6,$ and $24$, respectively. These correspond to the first three terms in \eqref{eq:rem55}. By \eqref{eq:app54V}, we have
\begin{equation}\label{eq:app54fourth}
    \begin{aligned}
 \frac{\partial_i\partial_a\partial_{\ol j}\partial_{\ol b}
                (fg\widetilde V_\Theta)}{b_0(0)^2}
   &=(\partial_i\partial_a f)(\partial_{\ol j}\partial_{\ol b}g)\\
 & -[\Rdeter]_{ji}(\partial_a f)(\partial_{\ol b}g)
          -[\Rdeter]_{ja}(\partial_i f)(\partial_{\ol b}g)\\
 & -[\Rdeter]_{bi}(\partial_a f)(\partial_{\ol j}g)
          -[\Rdeter]_{ba}(\partial_i f)(\partial_{\ol j}g).
\end{aligned}
\end{equation}
Setting $j=i$ and $b=a$ in \eqref{eq:app54fourth} and summing with factors $(\lambda_i\lambda_a)^{-1}$ gives
$$  \frac{\Delta_0^2(fg\widetilde V_\Theta)}{b_0(0)^2}
 =\Delta_0^2(fg)-\frac{\hat r}{\pi^2}
        \langle\partial f,\partial\bar g\rangle_\omega
 -\frac{2}{\pi^2}\langle \Rdeter,
                      \bar\partial\bar f\wedge\partial\bar g\rangle_\omega ,
$$
Multiplying by $6\Delta_0^2\phi_1$ gives the first term
in the braces in \eqref{eq:pm5}. For the second term, multiply \eqref{eq:app54fourth} by $(\lambda_i\lambda_j\lambda_a\lambda_b)^{-1}\ap{\ol i}\ap{j}\ap{\ol a}\ap{b}\phi_1$ and sum. 
By \eqref{eq:rddfddg}, the first product gives $\pi^{-3}$ times the contraction of $R$ with the second derivatives of $f$ and $g$. By the symmetry of the fourth derivatives of \(\phi_1\) in \(i,a\) and in \(j,b\), the other four products contribute equally after summation. By \eqref{eq:rricrrdetlocal}, their sum is
$$\frac{-4}{\pi^3}\innerproduct{R\circ\Rdeter}{\bar{\partial}\bar{f}\wedge\partial\bar{g}}.
$$ 
For the third term in \eqref{eq:rem55}, set $b=a$ in \eqref{eq:app54fourth} and sum over $a$ with factors $\lambda_a^{-1}$. Since $\partial_{\ol i}\partial_j\Delta_0\phi_1 =-[Ric_\omega]_{ij}$ at $0$, we then multiply by $-(\lambda_i\lambda_j)^{-1}[Ric_\omega]_{ij}$
and sum over $i,j$. The first product gives the contraction of $-Ric_\omega$. The other four products give, in order,
the scalar term
$\langle Ric_\omega,\Rdeter\rangle_\omega
 \langle\partial f,\partial\bar g\rangle_\omega$, the two compositions
$Ric_\omega\circ \Rdeter$ and
$\Rdeter\circ Ric_\omega$, and
$\frac{1}{2}\,\hat r\, Ric_\omega$. The three forms are paired with
$\bar\partial\bar f\wedge\partial\bar g$. All five terms carry
the factor $\pi^{-3}$.

When $\alpha=\beta=3$, the choices $\gamma=3$ and $2$ give the multiplicities $4$ and $12$, respectively. When $(\alpha,\beta)=(2,3)$ or $(3,2)$, both choices $\gamma=2$ and $1$ give the multiplicity $12$.
Therefore, we see that for the remaining terms in \eqref{eq:rem55}, at most three derivatives act on $fg\widetilde{\V}$. From \eqref{eq:app54V}, we can replace $fg\widetilde{\V}$ by $b_0(0)^2fg$ in these derivatives. Expanding the determinant gives 
$$\log V_\omega(z)=\log V_\omega(0)+\Delta_0\phi_1(z)+O(|z|^4).
$$
Hence we have
$$(\partial_{\ol i}\partial_j\Delta_0\phi_1)(z)
 =-[Ric_\omega]_{ij}(z)+O(|z|^2).
$$
This gives $D^{0,1}Ric_\omega$ in \eqref{eq:d01ricomega}. By \eqref{eq:defofk} and \cite{chinyubtstar}*{(2.10)}, we have $k(z)=O(|z|^2)$, so
$$
 \partial_i\Delta_0^2\phi_1=-\frac{\partial_i r}{2\pi},\quad
 \partial_{\ol i}\Delta_0^2\phi_1=-\frac{\partial_{\ol i} r}{2\pi},\quad
 \partial_{\ol i}\partial_j\Delta_0^2\phi_1
   =-\frac{\partial_{\ol i}\partial_j(r-k)}{2\pi}.
$$
Using these identities and $\pi\Delta_0(fg)=\innerproduct{\partial f}{\partial\bar{g}}$ in \eqref{eq:rem55},
we obtain \eqref{eq:pm5}. The common factor is $-\frac{b_0(0)}{192}$.

\textbf{Expansion of $\Delta_0\innerproduct{\bar{\partial}g\wedge\partial f}{\Rdeter}$.} By \eqref{eq:rsquare} and the expansion of $\ap{\ol i}\ap{j}\Delta_0\phi_1$ above, we have
\begin{equation}\label{eq:app54inverse}
\begin{aligned}
 \partial_a\partial_{\ol b}h^{ij}
 &=-\frac{\pi}{\lambda_i\lambda_j}
       \partial_{\ol i}\partial_j\partial_{\ol b}\partial_a\phi_1
  =-\frac{\pi^2}{\lambda_i\lambda_j}R_{ijba},\\
 (\Delta_0 h^{ij})(z)
 &=-\frac{\pi}{\lambda_i\lambda_j}
        (\partial_{\ol i}\partial_j\Delta_0\phi_1)(z)+O(|z|^2)
  =\frac{\pi}{\lambda_i\lambda_j}[ Ric_\omega]_{ij}(z)+O(|z|^2).
\end{aligned}
\end{equation}
Therefore, we obtain the local expression
$$  \innerproduct{\bar\partial g\wedge\partial f}{\Rdeter}=\sum_{i,j,a,b=1}^nh^{ia}[\Rdeter]_{ab}h^{bj}(\partial_i f)(\partial_{\bar j}g).
$$
A term with just one derivative on $h^{ia}$ or $h^{bj}$ vanishes at the origin. This leaves two cases:

$\textit{I.}$ Applying $\Delta_0$ to $h^{ia}$ and to $h^{bj}$ gives, respectively,
the two compositions in
\begin{equation*}
\begin{split}
         &\sum_{i,j,a=1}^n\frac{\pi^2}{\lambda_i\lambda_j\lambda_a}\big([ Ric_\omega]_{ia}[\Rdeter]_{aj}+[\Rdeter]_{ia}[ Ric_\omega]_{aj}\big)(\partial_i f)(\partial_{\bar j}g)\\
 &=\frac{1}{\pi}\langle Ric_\omega\circ \Rdeter
    +\Rdeter\circ Ric_\omega,
              \bar\partial\bar f\wedge\partial\bar g\rangle_\omega .
\end{split}
\end{equation*}
\textit{II.} Applying $\Delta_0$ to $[\Rdeter]_{ij}(\partial_i f)(\partial_{\bar j}g)$, we obtain the following expansion for fixed $i$ and $j$. The evaluation of $h^{ia}$ and $h^{bj}$ at $0$ gives the factor $\pi^2(\lambda_i\lambda_j)^{-1}$, which we include when summing over $i,j$.
$$
\begin{aligned}
 \Delta_0\big([\Rdeter]_{ij}(\partial_i f)(\partial_{\bar j}g)\big)
 &=\sum_{a=1}^n\frac{[\Rdeter]_{ij}}{\lambda_a}
               (\partial_a\partial_i f)(\partial_{\bar a}\partial_{\bar j}g)\\
 &+\sum_{a=1}^n\frac{\partial_{\bar a}[\Rdeter]_{ij}}{\lambda_a}
                  (\partial_a\partial_i f)(\partial_{\bar j}g)\\
 &+\sum_{a=1}^n\frac{\partial_a[\Rdeter]_{ij}}{\lambda_a}
                  (\partial_i f)(\partial_{\bar a}\partial_{\bar j}g)\\
 &+(\Delta_0[\Rdeter]_{ij})(\partial_i f)(\partial_{\bar j}g).
\end{aligned}
$$
After summation, by \eqref{eq:contractof2f2gwithrdeter} the first term on the right gives
$$ \frac{1}{\pi}\sum_{k=1}^n\innerproduct{D^{0,1}\bar\partial g(\overline{e_k})\otimes D^{1,0}\partial f(e_k)}{\Rdeter}.
$$
By \eqref{eq:d01rdeter} and \eqref{eq:d01dbargdf}, the next two terms give the pairings with $D^{0,1}\Rdeter$ in \eqref{eq:b1c2eq2}, each with the factor $1/\pi$. From \eqref{eq:khatdef}, we have
$$  \Delta_0[\Rdeter]_{ij}
   =-\partial_{\ol i}\partial_j\Delta_0\log V_\Theta
   =\frac{1}{2\pi}\partial_{\ol i}\partial_j(\hat r-\hat k).
$$
The last line gives
$(2\pi)^{-1}\innerproduct{\bar\partial\partial(\hat r-\hat k)}{
\bar\partial\bar f\wedge\partial\bar g}$,
which completes the derivation of \eqref{eq:b1c2eq2}.

\textbf{Expansion of $\Delta_\omega^2C_1(f,g)$.} In computing $b_{2,C_1(f,g)}$, we need to apply
$\Delta_\omega$ twice to $C_1(f,g)$.
The second Laplacian also differentiates the coefficients
of the first one.
By \eqref{eq:laplaciancoefficients} and \eqref{eq:app54inverse}, we have
\begin{equation}\label{eq:app54outer}
\begin{aligned}
 \frac{1}{32\pi^2}\Delta_\omega^2 C_1(f,g)
 &=\frac{1}{8\pi}\sum_{a,b}\Delta_0\big(h^{ab}\partial_a\partial_{\bar b} C_1(f,g)\big)\\
    &=\frac18\Delta_0^2 C_1(f,g)+\frac{1}{8\pi^2}\langle\bar\partial\partial C_1(f,g), Ric_\omega\rangle_\omega .
\end{aligned}
\end{equation}
The second term is exactly \eqref{eq:b2c13}. We compute the first using $-2\pi C_1(f,g)=\sum_{i,j}h^{ij}(\partial_i f)(\partial_{\ol j}g)$.

Now, we distribute the four derivatives in $\Delta_0^2C_1(f,g)$. By \eqref{eq:hijhigherorderterms} and \eqref{eqn:setting}, the first and pure second derivatives of $h^{ij}$ vanish at $0$. Two derivatives may belong to the same pair or to different pairs, with two choices in each case. When three derivatives act on $h^{ij}$, either pair can supply
the remaining derivative on $f$ or $g$.  Thus,
\begin{equation}\label{eq:app54product}
\begin{aligned}
 -2\pi\Delta_0^2 C_1(f,g)
 =&\pi\Delta_0^3(fg)\\
 &+2\sum_{i,j,a=1}^n\frac{\Delta_0 h^{ij}}{\lambda_a}
                 (\ap{i}\partial_a f)(\ap{\ol j}\partial_{\ol a}g)\\
 &+2\sum_{i,j,a,b=1}^n
       \frac{\partial_a\partial_{\ol b}h^{ij}}{\lambda_a\lambda_b}
                 (\ap{i}\partial_b f)(\partial_{\ol j}\ap{\ol a}g)\\
 &+2\sum_{i,j,a=1}^n\frac{\partial_a\Delta_0 h^{ij}}{\lambda_a}
                  (\ap{i} f)(\partial_{\ol j}\partial_{\ol a}g)\\
 &+2\sum_{i,j,a=1}^n\frac{\partial_{\ol a}\Delta_0 h^{ij}}{\lambda_a}
                  (\ap{i}\partial_a f)(\partial_{\ol j}g)\\
 &+\sum_{i,j=1}^n(\Delta_0^2h^{ij})(\ap{i} f)(\partial_{\ol j}g).
\end{aligned}
\end{equation}
By \eqref{eq:app54inverse} and \eqref{eq:rddfddg}, the second and third lines give the $Ric_\omega$ and $R$ contractions with the second derivatives of $f$ and $g$, with factors $2/\pi^2$ and $-2/\pi^2$, respectively. Differentiating the expansion of $\Delta_0 h^{ij}$ once gives the two terms involving $D^{0,1}Ric_\omega$ by \eqref{eq:d01ricomega} and \eqref{eq:d01dbargdf}.

Recall the expansion of $h^{ij}$ from \eqref{eq:hijhigherorderterms},
\begin{equation*}
    h^{ij}=\frac{\pi}{\lambda_{i}}\delta^{ij}-\frac{\pi}{\lambda_{i}\lambda_{j}}\frac{\p{2}\phi_{1}}{\pzj\pbzi}+\sum_{k=1}^{n}\frac{\pi}{\lambda_{i}\lambda_{j}\lambda_{k}}\frac{\p{2}\phi_{1}}{\pzj\pbzk}\frac{\p{2}\phi_{1}}{\pzk\pbzi}+O(|z|^{6})
\end{equation*}
By \eqref{eqn:setting}, each factor in the quadratic term must receive one holomorphic derivative and one anti-holomorphic derivative. For fixed $k$ this gives
$$ \begin{aligned}
 &\Delta_0^2\big((\partial_{\ol i}\partial_k\phi_1)
                    (\partial_{\ol k}\partial_j\phi_1)\big)\\
 &\quad=2(\partial_{\ol i}\partial_k\Delta_0\phi_1)
         (\partial_{\ol k}\partial_j\Delta_0\phi_1)
 +2\sum_{a,b=1}^n\frac{1}
                     {\lambda_a\lambda_b}(\partial_{\ol i}\partial_k\partial_{\ol b}\partial_a\phi_1)
                   (\partial_{\ol k}\partial_j\partial_{\ol a}\partial_b\phi_1).
\end{aligned}
$$
Multiplying by $\pi(\lambda_i\lambda_j\lambda_k)^{-1}$, summing over $k$ and including the linear term in \eqref{eq:hijhigherorderterms}, we obtain from \eqref{eq:ricsquare}, \eqref{eq:rsquare} and \eqref{eq:defofk}
$$  \Delta_0^2h^{ij}=\frac{1}{\lambda_i\lambda_j}
 \left(\frac12\partial_{\ol i}\partial_j(r-k)
        +2[Ric_\omega^2]_{ij}+2[R^2]_{ij}\right).
$$
We now collect the terms involving 
\begin{equation*}
    \sum_{j=1}^n\innerproduct{Ric_\omega}{D^{0,1}\bar{\partial}\bar{f}(\overline{e_j})\wedge D^{1,0}\partial\bar{g}(e_j)}
\end{equation*} in \eqref{eq:app54outer}. By the Hermitian symmetry of $([Ric_\omega]_{ij})$, the second line of \eqref{eq:app54product} and the first term on the right-hand side of \eqref{eq:b2c13} involve the same contraction. Their contributions to its coefficient in \eqref{eq:app54outer} add up to $ -\frac{1}{16\pi}\cdot\frac{2}{\pi^2} -\frac{1}{16\pi^3} =-\frac{1}{16}\cdot\frac{3}{\pi^3}.$
Finally, the term involving $R\circ Ric_\omega$ comes entirely from \eqref{eq:b2c13}. This gives \eqref{eq:b2c14}. 

\textbf{Cancellation of the terms involving $k$ and $\hat{k}$.} The estimates $\hat k(z)=O(|z|^2)$ and $k(z)=O(|z|^2)$ do not imply that the mixed second derivatives of $\hat k$ and $k$ vanish at $0$. We therefore keep these derivatives until we add the terms in
\eqref{eqn:b3recur}.
By \eqref{eq:b1c2first}, the contribution of \eqref{eq:b1c2eq2}
to $b_{1,C_2(f,g)}$ carries the factor $b_0(0)(8\pi^2)^{-1}$.
By \eqref{eq:b2formula}, the contribution of \eqref{eq:b2c14}
to $b_{2,C_1(f,g)}$ carries the factor $b_0(0)$.
The terms involving $\bar\partial\partial(\hat r-\hat k)$ and
$\bar\partial\partial(r-k)$ in $J+b_{1,C_2(f,g)}+b_{2,C_1(f,g)}$
thus add up to
\begin{equation*}
 \frac{b_0(0)}{2\pi^3}
 \Bigl(\underbrace{-\frac{6}{48}}_{\text{\eqref{eq:pm4}}}
       +\underbrace{\frac18}_{\text{\eqref{eq:pm7b1c2}}}\Bigr)
 \innerproduct{\bar\partial\partial(\hat r-\hat k)}
              {\bar\partial\bar f\wedge\partial\bar g}
 +\frac{b_0(0)}{2\pi^3}
 \Bigl(\underbrace{\frac{12}{192}}_{\text{\eqref{eq:pm5}}}
       -\underbrace{\frac1{16}}_{\text{\eqref{eq:pm8b2c1}}}\Bigr)
 \innerproduct{\bar\partial\partial(r-k)}
              {\bar\partial\bar f\wedge\partial\bar g}=0.
\end{equation*}

\section*{Acknowledgements}
This paper is based on part of the author's thesis completed at the Universit\"at zu K\"oln. The author would like to thank George Marinescu for his many valuable comments and suggestions on earlier drafts of this paper. He is also grateful to Chin-Yu Hsiao for providing the motivation for this work. 

\vspace{5pt}
\noindent\textbf{Declaration of AI use.} The original calculations in this paper were carried out
by the author without the use of AI. During the revision
of the manuscript, the author used ChatGPT to assist with
language editing and to help check the calculations.
The author takes full responsibility for the content
of this paper.
\bibliographystyle{unsrt}
  \bibliography{citation77}
  
\end{document}